\documentclass[11pt,oneside,english]{amsart}
\usepackage[T1]{fontenc}
\usepackage[utf8]{inputenc}
\usepackage{geometry}
\usepackage{amstext}
\usepackage[section]{placeins}
\usepackage{amssymb,mathrsfs,amsmath,amsfonts,amsthm}
\usepackage{graphicx}
\usepackage{microtype}
\usepackage[all,2cell]{xy} \UseAllTwocells \SilentMatrices
\usepackage[dvipsnames,table,xcdraw]{xcolor}

\definecolor{revisionblue}{RGB}{0,65,190}

\definecolor{darkred}{rgb}{0.7,0,0}
\newcommand{\defin}[1]{{\color{darkred}\emph{#1}}}
\usepackage[colorlinks = true,
            linkcolor = MidnightBlue,
            urlcolor  = MidnightBlue,
            citecolor = MidnightBlue,
            anchorcolor = black]{hyperref}
\usepackage{amscd}
\usepackage{tikz}
\usepackage{comment}

\newcommand{\deferfigurelabel}[1]{%
  \let\label\savedfigurelabel
  \AddToHookNext{env/figure/end}{\savedfigurelabel{#1}}}
\AddToHook{env/figure/begin}{%
  \let\savedfigurelabel\label
  \let\label\deferfigurelabel}

\renewenvironment{cases}{%
  \left\lbrace
  \begin{array}{@{}c@{\quad}l@{}}%
}{%
  \end{array}\right.%
}

\allowdisplaybreaks[1]
\def\opp{\mathsf{opp}}
\def\lex{\mathsf{lex}}

\newcommand\sbullet[1][.5]{\mathbin{\vcenter{\hbox{\scalebox{#1}{$\bullet$}}}}}

\newcommand\scirc[1][.5]{\mathbin{\vcenter{\hbox{\scalebox{#1}{$\circ$}}}}}

\usetikzlibrary{arrows,automata}
\usetikzlibrary{decorations.markings}
\usetikzlibrary{decorations.pathmorphing}
\usetikzlibrary{patterns, patterns.meta}

\definecolor{diagramgray}{HTML}{DEDEDE}
\definecolor{ribbonblue}{HTML}{0072B2}
\definecolor{ribbonorange}{HTML}{E69F00}
\definecolor{ribbonsky}{HTML}{56B4E9}
\definecolor{ribbongreen}{HTML}{009E73}
\definecolor{ribbonpurple}{HTML}{CC79A7}
\definecolor{ribbonyellow}{HTML}{F0E442}
\definecolor{ribbonvermillion}{HTML}{D55E00}
\definecolor{ribbonindigo}{HTML}{332288}
\tikzset{
  base shade/.style = {left color = black!25, right color = black!8},
  tile green/.style = {left color = ribbongreen!70, right color = ribbongreen!10},
  tile yellow/.style = {left color = ribbonyellow!97, right color = ribbonyellow!20},
  tile blue/.style = {left color = ribbonblue!85, right color = ribbonblue!10},
  tile sky/.style = {left color = ribbonsky!57, right color = ribbonsky!35},
  tile purple/.style = {left color = ribbonpurple!75, right color = ribbonpurple!30},
  tile azure/.style = {left color = ribbonblue!47, right color = ribbonblue!25},
  tile orange/.style = {left color = ribbonorange!82, right color = ribbonorange!35},
  ribbon hatch/.style = {
  pattern = {Lines[angle = 45, distance = 2.12pt, line width = 1.0pt]},
  pattern color = black!55},
  ribbon outline/.style = {draw = black,line width = 1pt},
  ribbon label/.style = {font = \small,inner sep = 1pt,text = black}, 
  on tile/.style = {path picture = {
    \path[tile #1] (tile-#1.south west) rectangle (tile-#1.north east);}},
  ribbon number/.style = {on tile = #1,inner sep = 0.6pt,
    execute at begin node = {\thickmuskip = 1mu}},
  ribbon A label/.style = {ribbon number = green},
  ribbon B label/.style = {ribbon number = yellow}
}
\newcommand{\shadetile}[2]{%
  \begin{scope}[local bounding box = tile-#1]
    \path[tile #1] #2;

  \end{scope}%
}
\newcommand{\shadebase}[2]{%
  \path[base shade] foreach \row/\endpoint in {#2}
    {(#1,-\row) rectangle (\endpoint,1-\row)};

}

\newcommand{\ribbonexamplebase}[1]{%
  \shadebase{0}{#1}
  \foreach \row/\endpoint in {#1} {
    \foreach \col in {1,...,\endpoint} {
      \draw[black!55,line width = 0.3pt]
        (\col-1,-\row) rectangle (\col,1-\row);

    }
  }
  \foreach \row in {1,...,4} {
    \node[font = \scriptsize,anchor = east] at (-0.2,0.5-\row) {\row};

  }
  \foreach \col in {1,...,4} {
    \node[font = \scriptsize] at (\col-0.5,0.28) {\col};

  }
}
\newcommand{\ribbonwrappingexample}[2]{%
  \ribbonexamplebase{1/2,2/2,3/2,4/2}
  \shadetile{green}{(2,0) rectangle (3,-2)}
  \path[ribbon hatch] (2,0) rectangle (3,-2);

  \draw[black!55,line width = 0.3pt] (2,-1)--(3,-1);

  \draw[ribbon outline, line width = 0.06cm] (2,0) rectangle (3,-2);

  \shadetile{yellow}{
    (3,0)--(4,0)--(4,-3)--(2,-3)--(2,-2)--(3,-2)--cycle}
  \draw[black!55,line width = 0.3pt]
    (3,-1)--(4,-1) (3,-2)--(4,-2) (3,-2)--(3,-3);

  \draw[ribbon outline, line width = 0.06cm]
    (3,0)--(4,0)--(4,-3)--(2,-3)--(2,-2)--(3,-2)--cycle;

  \draw[black,line width = 1pt]
    (0,0)--(4,0)--(4,-3)--(2,-3)--(2,-4)--(0,-4)--cycle;

  \node[ribbon label,font = \scriptsize,ribbon A label] at (2.5,-1) {$A:#1$};

  \node[ribbon label,font = \scriptsize,ribbon B label] at (3.5,-1.5) {$B:#2$};

}
\newcommand{\ribbonindependentexample}[2]{%
  \ribbonexamplebase{1/3,2/3,3/1,4/1}
  \shadetile{green}{(3,0) rectangle (4,-2)}
  \path[ribbon hatch] (3,0) rectangle (4,-2);

  \draw[black!55,line width = 0.3pt] (3,-1)--(4,-1);

  \draw[ribbon outline, line width = 0.06cm] (3,0) rectangle (4,-2);

  \shadetile{yellow}{(1,-2) rectangle (2,-4)}
  \draw[black!55,line width = 0.3pt] (1,-3)--(2,-3);

  \draw[ribbon outline, line width = 0.06cm] (1,-2) rectangle (2,-4);

  \draw[black,line width = 1pt]
    (0,0)--(4,0)--(4,-2)--(2,-2)--(2,-4)--(0,-4)--cycle;

  \node[ribbon label,font = \scriptsize,ribbon A label] at (3.5,-1) {$A:#1$};

  \node[ribbon label,font = \scriptsize,ribbon B label] at (1.5,-3) {$B:#2$};

}

\numberwithin{equation}{section}
\numberwithin{figure}{section}
\theoremstyle{definition}
\newtheorem{theorem}{Theorem}[section]
\newtheorem{lemma}[theorem]{Lemma}

\newtheorem{definition}[theorem]{Definition}

\newtheorem{proposition}[theorem]{Proposition}

\newtheorem{corollary}[theorem]{Corollary}

\newtheorem{example}[theorem]{Example}

\usepackage{babel}

\begin{document}

\def\barone{\overline{1}}
\def\barzero{\overline{0}}
\def\ch{\mathsf{ch}}
\def\End{\mathsf{End}}
\def\GL{\mathsf{GL}}
\def\H{\mathsf{H}}
\def\Coind{\mathsf{Coind}}
\def\Ind{\mathsf{Ind}}
\def\Lie{\mathsf{Lie}}
\def\sch{\mathsf{sch}}
\def\thin{\mathsf{thin}}
\def\ve{\varepsilon}

\def\t{\mathsf{t}}

\def\lra{\longrightarrow}

\title[Gruson--Serganova character formula]{Gruson--Serganova character formula for~the~periplectic~Lie~superalgebra}

\author{Mee Seong Im}
\address{Department of Mathematics, Johns Hopkins University, Baltimore, MD 21218, USA\newline
  \hspace*{\parindent}Department of Mathematics, United States Naval Academy, Annapolis, MD 21402, USA}
\email{\href{mailto:meeseong@jhu.edu}{meeseong@jhu.edu}}

\dedicatory{Dedicated to Daniel K. Nakano on the occasion of his sixtieth birthday}

\author{Shifra Reif}
\address{Department of Mathematics, Bar-Ilan University, Ramat Gan, Israel}
\email{\href{mailto:shifra.reif@biu.ac.il}{shifra.reif@biu.ac.il}}

\date{December 27, 2026}


\begin{abstract}
We give a Gruson--Serganova type character formula for finite-dimensional simple modules over the periplectic Lie superalgebra. In supercharacter form, it is a finite signed sum of thin Euler characters indexed by reduced ribbon tilings. Ordinary character, dimension, and superdimension formulas follow.
\end{abstract}
\maketitle
\vspace{-1.5\baselineskip}

\section{Introduction}
We prove a character formula for finite-dimensional simple modules over the periplectic Lie superalgebra $\mathfrak p(n)$ in the style of Gruson and Serganova~\cite{GS10}. This means that we express the character of a simple module as a finite integral linear combination of Euler characteristics, which are virtual characters obtained as alternating sums of characters of cohomology groups on flag supervarieties.

Gruson and Serganova obtained such formulas for orthosymplectic Lie superalgebras using geometric induction and weight diagrams. The choice of a suitable parabolic subgroup is part of their construction. Gorelik and Heidersdorf~\cite{GH23} proved a Gruson--Serganova type character formula for $\mathfrak{gl}(m|n)$.

Following the ribbon combinatorics of Hwang and Kwon~\cite{HK21}, we parametrize the Euler terms appearing in our formula by reduced ribbon tilings. Fix $n\ge1$ and a dominant integral weight $\lambda = (\lambda_1 \ge \ldots \ge \lambda_n)\in\mathbb Z^n$. A tiling starting from the diagram of $\lambda$ is reduced if it has no wrapping pair and no removable domino column at its endpoint. Such a column consists entirely of vertical dominoes at the right edge of the initial block of equal rows. Write $\mathcal T(\lambda)$ for the set of reduced tilings, $|T|$ for the number of ribbons, and $\nu(T)$ for the endpoint weight. These notions are defined precisely in Sections~\ref{sec:weight_ribbon_diagrams}--\ref{section_proof_char_formula_pn}.

Let $L(\lambda)$ be the simple highest weight module and $\mathcal E(\lambda)$ the thin Euler character, with the normalizations of Section~\ref{section:periplectic_Lie_superalgebra}. We state the formula in terms of supercharacters, denoted by $\sch$.

\begin{theorem}
\label{thm_main_character_formula}
For every dominant integral weight $\lambda$, the set $\mathcal T(\lambda)$ is finite and
\begin{equation}
\label{eq:main_character_formula}
\sch\: L(\lambda)
 =
\sum_{T\in\mathcal T(\lambda)}(-1)^{|T|}\mathcal E(\nu(T)).
\end{equation}
\end{theorem}

Two key results lead to the proof. Balagovi\'{c} et al.~\cite[Theorem~6.3.3]{Banff} computed the multiplicities of simple modules in thin Kac modules using weight diagrams. Hwang and Kwon~\cite[Section~3.1]{HK21} gave a clearer combinatorial description by translating the admissible bead moves into ribbons. Their bead ribbon correspondence lets us interpret paths in the inverse multiplicity matrix as ordered tilings.

We cancel the numberings of wrapping tilings and regroup the remaining tilings according to their reduced parts. For a reduced tiling ending at $\mu$, the Euler term $\mathcal E(\mu)$ gathers all its tail domino completions. The thin denominator identity~\cite[Theorem~3.2]{HIR21} identifies this sum with the Euler character. A ribbon recursion computes the finite set $\mathcal T(\lambda)$.

The supercharacter formula gives ordinary character, dimension, and superdimension formulas. These are presented in Section~\ref{section_proof_char_formula_pn}, together with a comparison with the superdimension formula of Entova-Aizenbud and Serganova~\cite{ES22}.

Throughout this paper, the ground field is $\mathbb C$.

\subsection*{Acknowledgments}
M.~S. Im thanks the University of Bologna in Bologna, Italy, and the SwissMAP Research Station in Les Diablerets, Switzerland, for providing conducive working environments. S. Reif thanks the U.S. Naval Academy for its hospitality during the early stages of this paper. Reif also thanks the Institute for Advanced Study in Princeton for its hospitality and support. Im is partially supported by Simons Collaboration Award 994328, and Reif by Israel Science Foundation grants 1221/17 and 1957/21.

\subsection*{AI disclosure}
Most of the mathematical work was completed before AI was adopted in the field, with AI used only to verify correctness, leading to a revision of Definition~\ref{def_euler_labels}\eqref{defn_tiling_shift} and the addition of the dimension formulas in Corollary~\ref{cor_ordinary_dimension}. The authors take full responsibility for the paper.

\section{Periplectic Lie superalgebra}
\label{section:periplectic_Lie_superalgebra}

Let $V = V_{\barzero}\oplus V_{\barone}$ be a $\mathbb{Z}_2$-graded vector superspace, where $\dim V = (m|n)$. Thus $\dim V_{\barzero} = m$ and $\dim V_{\barone} = n$. The parity of a homogeneous vector $v\in V$ is denoted by $\overline{v}\in \mathbb{Z}/2\mathbb{Z}$, with $\overline{v} = \bar{0}$ for $v\in V_{\barzero}$ and $\overline{v} = \bar{1}$ for $v\in V_{\barone}$. We denote parity reversal by $\Pi$.

\subsection{The periplectic Lie superalgebra}
\label{subsection_pn}
The general linear Lie superalgebra is the endomorphism algebra
$\End(V) = \mathfrak{gl}(m|n)_{\barzero}\oplus\mathfrak{gl}(m|n)_{\barone}$,
with the induced $\mathbb Z_2$-grading.

Now let $m = n$ and let $(\cdot,\cdot)$ be a nondegenerate odd symmetric form. Thus $(v,w) = (w,v)$ and $(v,w) = 0$ whenever $\overline v = \overline w$. A homogeneous endomorphism $X\in\End(V)$ preserves the form if
\[
(Xv,w)+(-1)^{\overline X\,\overline v}(v,Xw) = 0
\]
for all homogeneous $v,w\in V$. The form preserving endomorphisms constitute the \defin{periplectic Lie superalgebra} $\mathfrak p(n)$. We write $\mathfrak g := \mathfrak p(n)$.
Then $\mathfrak{g} = \mathfrak{g}_{\overline{0}}\oplus \mathfrak{g}_{\overline{1}}$, where
$\mathfrak{g}_{\overline{0}} \cong \mathfrak{gl}(n) =: \mathfrak{g}_{0}$ and $\mathfrak{g}_{\overline{1}} \cong \mathfrak{g}_{-1} \oplus \mathfrak{g}_{1}$,
where
\begin{equation*}
\mathfrak{g}_{-1} =
\left\{
\begin{pmatrix}
0 & 0 \\
C & 0\\
\end{pmatrix}
: C = -C^{\t}\right\}
\mbox{ and }
\mathfrak{g}_{1} =
\left\{
\begin{pmatrix}
0 & B \\
0 & 0\\
\end{pmatrix}
: B = B^{\t}
\right\}.
\end{equation*}

\subsection{Category of finite-dimensional integrable representations}
\label{subsection_cat_fd}
Let $G$ be the periplectic algebraic supergroup with $\Lie(G) = \mathfrak g$ and even subgroup $G_0\cong\GL(n)$. Let \defin{$\mathcal{F}_n$} be the abelian category of finite-dimensional representations of $G$. Equivalently, its objects are the finite-dimensional $\mathfrak g$-modules whose restriction to $\Lie(G_0)$ integrates to an algebraic representation of $G_0$.
See \cite[Section 2.2]{Banff} for more detail.

\subsection{Roots and weights of \texorpdfstring{$\mathfrak{p}(n)$}{pn}}
\label{subsection_roots_weights}
Let $\mathfrak{h}$ be the standard Cartan subalgebra of $\mathfrak{g}_0$ with canonical dual basis $\{ \ve_1,\ldots, \ve_n\}$ for $\mathfrak{h}^*$.
Let $\Delta = \Delta_{-1} \cup \Delta_0 \cup \Delta_{1}$, the set of $\mathbb{Z}$-graded roots,
where
$\Delta_0 = \{ \ve_i-\ve_j : i\ne  j \}$,
$\Delta_{-1} = \{ -\ve_i - \ve_j : 1\leq i < j\leq n \}$, and
$\Delta_1 = \{\ve_i + \ve_j: 1\leq i < j\leq n\} \cup \{2\ve_i:1\leq i\leq n\}$.
Here $\Delta_j$ is the root set of $\mathfrak g_j$.
Fix $\Delta_{\overline0}^+ = \{\ve_i-\ve_j:1\leq i<j\leq n\}$ and the corresponding Borel subalgebra $\mathfrak b_0\subseteq\mathfrak g_0$. We use the Borel subalgebra
\[
\mathfrak b^{\thin} = \mathfrak b_0\oplus\mathfrak g_{-1}.
\]
Unless explicitly stated otherwise, $\Delta_{\overline1}^+$ denotes the odd positive roots for the thin choice, namely $\Delta_{-1}$.
In the positive root order, $\eta$ lies below $\nu$ when $\nu-\eta$ is a nonnegative integral sum of roots in $\Delta_{\barzero}^+\cup\Delta_{-1}$.

For a root $\alpha\in\Delta$, write $\mathfrak g_\alpha$ for its root space. The weights of the finite-dimensional modules in $\mathcal{F}_n$ have the form
\[
\lambda = (\lambda_1,\ldots, \lambda_n) = \sum_{i = 1}^{n} \lambda_i \ve_i,
\qquad
\mbox{where }
\lambda_i \in \mathbb{Z}.
\]
For a weight module $M$, let $M_\mu$ be its weight $\mu$ space and $M_{\mu,\bar a}$ its parity $\bar a$ part. We use formal exponentials, with $e^\mu e^\eta = e^{\mu+\eta}$, and write
\[
\ch\: M := \sum_\mu\dim M_\mu\,e^\mu,
\qquad
\sch\: M := \sum_\mu
\bigl(\dim M_{\mu,\barzero}-\dim M_{\mu,\barone}\bigr)e^\mu.
\]
We say a weight $\lambda$ is \defin{dominant (integral)} if $\lambda_1 \geq \lambda_2 \geq \ldots \geq \lambda_n$.
Define the \defin{parity} of $\lambda$ as
\begin{equation}
p(\lambda) =
\begin{cases}

\dfrac{1}{2} \displaystyle{\sum_{i = 1}^{n}} \lambda_i
\: \mathsf{mod } \: 2
&\mbox{ if } \displaystyle{\sum_{i = 1}^{n}} \lambda_i \mbox{ is even}, \\
\dfrac{1}{2} \left( \displaystyle{\sum_{i = 1}^{n}} \lambda_i +1 \right) \mathsf{mod } \: 2
&\mbox{ if } \displaystyle{\sum_{i = 1}^{n}} \lambda_i \mbox{ is odd}. \\
\end{cases}
\end{equation}
Let $L(\lambda)$ be the simple module of highest weight $\lambda$ with respect to $\mathfrak b^{\thin}$. We choose its parity so that a highest weight vector has parity $p(\lambda)$.
Let $V(\lambda)$ be the simple finite-dimensional $\mathfrak{g}_0$-module with highest weight $\lambda$ with respect to the fixed Borel $\mathfrak{b}_0\subseteq \mathfrak{g}_0$, having parity $p(\lambda)$.

Let $\rho := {\sum_{i = 1}^{n}} (n-i) \ve_i$. Given a weight $\lambda$, define $\lambda^\rho := \lambda + \rho$. Note that $\lambda$ is dominant if and only if the sequence of integral coordinates for $\lambda^\rho = (\lambda_1^{\rho},\ldots, \lambda_n^{\rho})$ is strictly decreasing. We write $P_n$ for the set of \defin{dominant integral weights}.

\subsection{Some notations for roots and weights}
\label{subsection_notations_roots_wts}

Let $W = S_n$ act by permuting the coordinate weights. Define
\begin{equation}
R_0 := \prod_{\alpha\in\Delta_{\overline 0}^+}(1-e^{-\alpha}),
\qquad
R_{-1} := \prod_{\alpha\in\Delta_{-1}}(1-e^{-\alpha}),
\qquad
R := \frac{R_0}{R_{-1}}.
\end{equation}

Given $w\in W$, let $\ell(w)$ be the length of the symmetric group element $w$.
Define
$\mathcal{F}_W(a) := \displaystyle{\sum_{w\in W}} (-1)^{\ell(w)} w(a)$.

\subsection{Thin Kac modules}
\label{subsection_thin_Kac_mod}
For a Lie subsuperalgebra $\mathfrak a\subseteq\mathfrak g$, write $\Coind_{\mathfrak a}^{\mathfrak g}$ for coinduction.

For a dominant weight $\lambda$, define the \defin{thin Kac module} associated to $\lambda$ by
\[
\nabla(\lambda) = \Coind_{\mathfrak{g}_0\oplus\mathfrak{g}_1}^{\mathfrak{g}}V(\lambda).
\]
As a $\mathfrak g_{\barzero}$-module, $\nabla(\lambda)\cong\bigwedge(\mathfrak g_{-1}^*)\otimes V(\lambda)$. Its supercharacter is
\begin{equation}
\label{eqn_thin_Kac_sch}
\sch\: (\nabla(\lambda))
 = (-1)^{p(\lambda)}\dfrac{R_{-1}}{e^{\rho}R_0}\mathcal F_W(e^{\lambda+\rho})
 = (-1)^{p(\lambda)}\dfrac{R_{-1}}{e^{\rho}R_0}
\sum_{w\in W}(-1)^{\ell(w)}e^{w(\lambda+\rho)}.
\end{equation}
See~\cite[Lemma~2.4.1]{IRS21}.

\subsection{Gruson--Serganova character-type formulae}
\label{Geometric parabolic induction}
We consider the standard scalar product on $\mathfrak{h}^{*}$ such
that $(\ve_{i},\ve_{j}) = \delta_{ij}$. Let $a_1 \geq a_2 \geq \ldots \geq a_n$.
Given $\lambda = a_{1}\varepsilon_{1} + \ldots + a_{n}\varepsilon_{n}\in P_n$,
let $k$ be the maximal index for which $a_{k} = a_{1} =: a$, that is
\begin{equation}
\lambda = \underbrace{a \ve_1 + a \ve_2 + \ldots + a \ve_k}_{\text{\defin{tail of weight}}} + a_{k+1} \ve_{k+1} + \ldots + a_n \ve_n.
\end{equation}
Set $\widetilde{\lambda} := -\sum_{i = k+1}^{n}i\varepsilon_{i}$.
Then
\[
\mathfrak{k}_{\lambda} := \mathfrak{h}\oplus\bigoplus_{(\alpha,\widetilde{\lambda}) = 0}\mathfrak{g}_{\alpha},\quad\mathfrak{r}_{\lambda} := \bigoplus_{(\alpha,\widetilde{\lambda})>0}\mathfrak{g}_{\alpha}.
\]
The sum $\mathfrak k_\lambda\oplus\mathfrak r_\lambda$ is parabolic, with \defin{Levi subalgebra} $\mathfrak k_\lambda$ and \defin{nilpotent radical} $\mathfrak r_\lambda$. For the geometric realization of the thin Euler characters, we use the \defin{opposite parabolic}
\[
\mathfrak q_\lambda^{\opp}
 := \mathfrak k_\lambda\oplus\bigoplus_{(\alpha,\widetilde\lambda)<0}\mathfrak g_\alpha,
\]
and its corresponding subgroup $Q_\lambda^{\opp}\subseteq G$. Its even part contains the lower triangular Borel of $\GL(n)$, whereas our dominant weights are defined relative to the upper triangular Borel $\mathfrak b_0$.

Let $\mathbb C_\lambda$ be the one dimensional representation of $Q_\lambda^{\opp}$ of weight $\lambda$, placed in parity $p(\lambda)$. It exists since the first $k$ coordinates of $\lambda$ are equal, so $\lambda$ vanishes on $\mathfrak h\cap[\mathfrak k_\lambda,\mathfrak k_\lambda]$. The radical acts trivially. We use the \defin{associated line bundle}
\[
\mathcal L_\lambda := G\times_{Q_\lambda^{\opp}}\mathbb C_\lambda,
\qquad 
\mbox{where } (gq,v)\sim(g,qv).
\]
In particular, its fiber at the identity coset has weight $\lambda$. Set
\begin{equation}
\label{eqn_geometrization}
\mathcal E(\lambda)
 := \sum_{i\ge0}(-1)^i\sch\,\H^i
\bigl(G/Q_\lambda^{\opp},\mathcal L_\lambda\bigr).
\end{equation}

Write
\[
\Delta_{\overline1}^+(\mathfrak r_\lambda)
 = \{-\varepsilon_i-\varepsilon_j:1\le i<j\le n,\ j>k\}.
\]
Here $\mathfrak r_\lambda$ is the radical of the original parabolic, not of its opposite. The odd tangent space of $G/Q_\lambda^{\opp}$ at the identity coset has precisely the weights in $\Delta_{\overline1}^{+}(\mathfrak r_\lambda)$, so the odd cotangent weights are $-\alpha$ for $\alpha\in \Delta_{\overline1}^{+}(\mathfrak r_\lambda)$.

The following formula is obtained as in~\cite[Section~4, Proposition~1]{GS10}.

\begin{proposition}
\label{prop:euler_geometric_normalization}
With these conventions,
\begin{equation}
\label{eqn_Euler_char}
\mathcal E(\lambda) = (-1)^{p(\lambda)}e^{-\rho}R_0^{-1}
\mathcal F_W\left(e^{\lambda+\rho}
\prod_{\alpha\in \Delta_{\overline1}^{+}(\mathfrak r_\lambda)}(1-e^{-\alpha})\right).
\end{equation}
In particular, $\mathcal E(\lambda)$ is a finite virtual supercharacter.
\end{proposition}

\begin{example}
If the maximal tail has length one, then $\Delta_{\overline1}^{+}(\mathfrak r_\lambda) = \Delta_{-1}$ and $\mathcal E(\lambda) = \sch\: \nabla(\lambda)$. If $\lambda = (a,\ldots,a)$, then $Q_\lambda^{\opp} = G$ and the quotient is a point, so $\mathcal E(\lambda) = (-1)^{p(\lambda)}e^\lambda$. In particular, $\mathcal E(0) = 1$.
\end{example}

\section{Weight diagrams and ribbon diagrams}
\label{sec:weight_ribbon_diagrams}

We recall two combinatorial models for the decomposition numbers of modules over $\mathfrak p(n)$, which are weight diagrams and ribbon diagrams.

\subsection{Weight diagram and decomposition numbers}
\label{subsection_decomposition_nbs}

\label{subsection_weight_diagrams}

Following~\cite[Section~5.1]{Banff}, write
\[
c_\lambda := \{\lambda^\rho_1,\ldots,\lambda^\rho_n\}\subseteq\mathbb Z,
\qquad
\lambda^\rho = \sum_{i = 1}^n\lambda_i^\rho\varepsilon_i.
\]
The \defin{weight diagram} $d_\lambda$ labels each integer $i$ by $\sbullet[1.50]$ if $i\in c_\lambda$ and by $\scirc[1.50]$ otherwise. We refer to the black balls as \defin{beads}, and say that $i$ is \defin{occupied} if $i\in c_\lambda$.

\begin{example}
\label{ex_weight_diag}
Let $\lambda = 0$, the zero weight. Then the associated diagram $d_{\lambda}$ is:
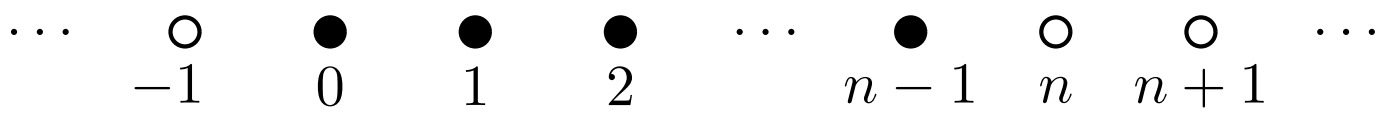
\[
\begin{tikzpicture}[scale = 0.48, decoration = {
    markings,
    mark = at position 0.5 with {\arrow{>}}}]

\begin{scope}[shift = {(0,0)}]

\node at (0,0) {$\ldots$};

\draw[thick] (2.2,0) arc (0:360:2.0mm);

\draw[thick,fill = black] (4.2,0) arc (0:360:2.0mm);

\draw[thick,fill = black] (6.2,0) arc (0:360:2.0mm);

\draw[thick,fill = black] (8.2,0) arc (0:360:2.0mm);

\node at (10,0) {$\ldots$};

\draw[thick,fill = black] (12.2,0) arc (0:360:2.0mm);

\draw[thick] (14.2,0) arc (0:360:2.0mm);

\draw[thick] (16.2,0) arc (0:360:2.0mm);

\node at (18,0) {$\ldots$};

\node at (1.75,-0.75) {$-1$};

\node at (4,-0.75) {$0$};

\node at (6,-0.75) {$1$};

\node at (8,-0.75) {$2$};

\node at (12,-0.75) {$n-1$};

\node at (14,-0.80) {$n$};

\node at (16,-0.75) {$n+1$};

\end{scope}

\end{tikzpicture}
\]
\end{example}

\begin{example}
\label{ex_running_ex}
Let $\lambda = (5,5,2,0,0,0,-2)\in P_7$.
Then $\lambda^{\rho} = (11,10,6,3,2,1,-2)$, and its weight diagram is:
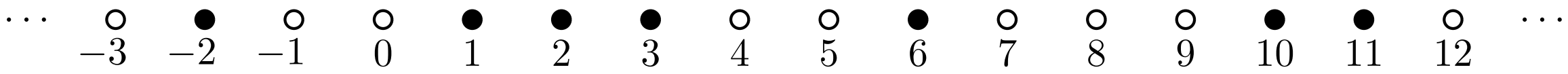
\[
\begin{tikzpicture}[scale = 0.435, decoration = {
    markings,
    mark = at position 0.5 with {\arrow{>}}}]
\begin{scope}[shift = {(0,0)}]
%\draw[thin,yellow] (0,0) grid (5,4);

%\draw[thin,green] (5,0) grid (10,4);

\node at (-10,0) {$\ldots$};

\draw[thick] (-7.8,0) arc (0:360:2.0mm);

\draw[thick,fill = black] (-5.8,0) arc (0:360:2.0mm);

\draw[thick] (-3.8,0) arc (0:360:2.0mm);

\draw[thick] (-1.8,0) arc (0:360:2.0mm);

\draw[thick,fill = black] (0.2,0) arc (0:360:2.0mm);

\draw[thick,fill = black] (2.2,0) arc (0:360:2.0mm);

\draw[thick,fill = black] (4.2,0) arc (0:360:2.0mm);

\draw[thick] (6.2,0) arc (0:360:2.0mm);

\draw[thick] (8.2,0) arc (0:360:2.0mm);

\draw[thick,fill = black] (10.2,0) arc (0:360:2.0mm);

\draw[thick] (12.2,0) arc (0:360:2.0mm);

\draw[thick] (14.2,0) arc (0:360:2.0mm);

\draw[thick] (16.2,0) arc (0:360:2.0mm);

\draw[thick,fill = black] (18.2,0) arc (0:360:2.0mm);

\draw[thick,fill = black] (20.2,0) arc (0:360:2.0mm);

\draw[thick] (22.2,0) arc (0:360:2.0mm);

\node at (-8.30,-0.75) {$-3$};

\node at (-6.30,-0.75) {$-2$};

\node at (-4.30,-0.75) {$-1$};

\node at (-2,-0.75) {$0$};

\node at (0,-0.75) {$1$};

\node at (2,-0.75) {$2$};

\node at (4,-0.75) {$3$};

\node at (6,-0.75) {$4$};

\node at (8,-0.75) {$5$};

\node at (10,-0.75) {$6$};

\node at (12,-0.75) {$7$};

\node at (14,-0.75) {$8$};

\node at (16,-0.75) {$9$};

\node at (18,-0.75) {$10$};

\node at (20,-0.75) {$11$};

\node at (22,-0.75) {$12$};

\node at (24,0) {$\ldots$};

\end{scope}

\end{tikzpicture}
\]
\end{example}

We draw admissible bead moves as \defin{arcs} and define the set $\blacktriangle(\lambda)$ as in~\cite[Section~6.2, equation~(36)]{Banff}.

Let
$f_{\lambda} : \mathbb{Z} \lra \{ 0,1 \}$ be defined by the condition that $f_\lambda(i) = 1$ if $i\in c_{\lambda}$, and $0$ otherwise.
This can be drawn on the integer line and marking a black point at every $i\in c_\lambda$.
Let $g_{\lambda}(i) = (-1)^{f_\lambda(i)+1}$ for $i\in\mathbb{Z}$.
For any $j<i$, let
\begin{equation*}
r_\lambda^+(i,j) = \sum_{s = j}^{i-1} g_\lambda(s),
\end{equation*}
For an occupied position $i$, the admissibility condition below determines when we draw an arc from $i$ to $j$.
For each $i\in c_\lambda$, let
\begin{equation}
\label{eqn_allowed_left_jumps}
\overset{\leftarrow i}{\blacktriangle}(\lambda) =
\left\{\, j :  j < i,\ r_\lambda^+(i,j) = 0,\ r_\lambda^+(i,s)\ge 0 \mbox{ for all } j<s<i\,\right \}.
\end{equation}
For an arc from $i$ to $j$, the destination $j$ is empty and the open interval $(j,i)$ contains one more black bead than empty slot. Reading this interval from right to left, every initial segment contains at least as many black beads as empty slots.
Then we define
\begin{equation}
\label{eqn_blacktri_lambda}
\begin{split}
\blacktriangle(\lambda) & =
\left\{ \mu : \mu\in P_n,\ f_\mu(i)+\sum_{j\in\overset{\leftarrow i}{\blacktriangle}(\lambda)} f_\mu(j) = 1 \mbox{ for all } i\in c_\lambda  \right\}.
\end{split}
\end{equation}

The set in~\eqref{eqn_allowed_left_jumps} lists the targets of the admissible bead moves from $i$. Condition~\eqref{eqn_blacktri_lambda} says that each bead either stays at its original position or moves to one of these targets.

\begin{example}
\label{ex_bd_ribbons}
Continuing Example~\ref{ex_running_ex}, we have
$\overset{\leftarrow 3}{\blacktriangle}(\lambda) = \{-1,-3\}$,
$\overset{\leftarrow 2}{\blacktriangle}(\lambda) = \{0\}$, and
$\overset{\leftarrow 11}{\blacktriangle}(\lambda) = \{9\}$.
The following diagram shows all arcs:
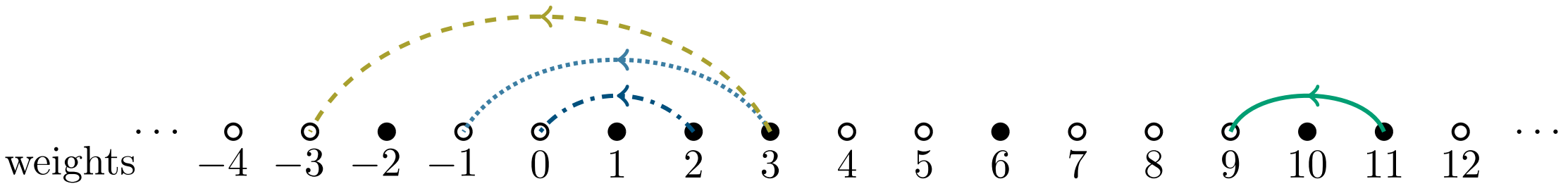
\[
\begin{tikzpicture}[scale = 0.36, decoration = {
    markings,
    mark = at position 0.5 with {\arrow{>}}}]

\begin{scope}[shift = {(0,0)}]
% \draw[thin,yellow] (0,0) grid (5,4);

% \draw[thin,green] (5,0) grid (10,4);

\node at (-12,0) {$\ldots$};

\draw[thick] (-9.8,0) arc (0:360:2.0mm);

\draw[thick] (-7.8,0) arc (0:360:2.0mm);

\draw[thick,fill = black] (-5.8,0) arc (0:360:2.0mm);

\draw[thick] (-3.8,0) arc (0:360:2.0mm);

\draw[thick] (-1.8,0) arc (0:360:2.0mm);

\draw[thick,fill = black] (0.2,0) arc (0:360:2.0mm);

\draw[thick,fill = black] (2.2,0) arc (0:360:2.0mm);

\draw[thick,fill = black] (4.2,0) arc (0:360:2.0mm);

\draw[thick] (6.2,0) arc (0:360:2.0mm);

\draw[thick] (8.2,0) arc (0:360:2.0mm);

\draw[thick,fill = black] (10.2,0) arc (0:360:2.0mm);

\draw[thick] (12.2,0) arc (0:360:2.0mm);

\draw[thick] (14.2,0) arc (0:360:2.0mm);

\draw[thick] (16.2,0) arc (0:360:2.0mm);

\draw[thick,fill = black] (18.2,0) arc (0:360:2.0mm);

\draw[thick,fill = black] (20.2,0) arc (0:360:2.0mm);

\draw[thick] (22.2,0) arc (0:360:2.0mm);

\node at (24,0) {$\ldots$};

%%%%%%%%%%%%%%%%%%%%%%%%%%%%%%%%%%%%%%%%%%

\node at (-10.30,-0.85) {$-4$};

\node at (-8.30,-0.85) {$-3$};

\node at (-6.30,-0.85) {$-2$};

\node at (-4.30,-0.85) {$-1$};

\node at (-2,-0.85) {$0$};

\node at (0,-0.85) {$1$};

\node at (2,-0.85) {$2$};

\node at (4,-0.85) {$3$};

\node at (6,-0.85) {$4$};

\node at (8,-0.85) {$5$};

\node at (10,-0.85) {$6$};

\node at (12,-0.85) {$7$};

\node at (14,-0.85) {$8$};

\node at (16,-0.85) {$9$};

\node at (18,-0.85) {$10$};

\node at (20,-0.85) {$11$};

\node at (22,-0.85) {$12$};

\node at (-14.25,-0.85) {weights};

\draw[line width = 0.4mm,ribbonsky!70!black,densely dotted,postaction = {decorate}] (4,0) .. controls (2.5,2.5) and (-2.5,2.5) .. (-4,0);

\draw[line width = 0.4mm,ribbonyellow!70!black,dashed,postaction = {decorate}] (4,0) .. controls (2,4) and (-6,4) .. (-8,0);

\draw[line width = 0.4mm,ribbongreen,postaction = {decorate}] (20,0) .. controls (19.5,1.25) and (16.5,1.25) .. (16,0);

\draw[line width = 0.4mm,ribbonblue!70!black,dash dot,postaction = {decorate}] (2,0) .. controls (1,1.25) and (-1,1.25) .. (-2,0);

\end{scope}

\end{tikzpicture}
\]
\hspace*{\fontdimen2\font}
So
\begin{align*}
\blacktriangle(\lambda) & =
\{ (5, 5, 2, 0, 0, 0, -2), (5, 5, 2, 0, -1, -1, -2),
(4, 4, 2, 0, 0, 0, -2), \\
&\qquad (4, 4, 2, 0, -1, -1, -2), (5, 5, 2, -1, -1, -2, -2),
(5, 5, 2, -2, -2, -2, -2), \\
&\qquad (4, 4, 2, -1, -1, -2, -2), (4, 4, 2, -2, -2, -2, -2),
(5, 5, 2, -1, -1, -3, -3), \\
&\qquad (5, 5, 2, -2, -2, -3, -3), (4, 4, 2, -1, -1, -3, -3), (4, 4, 2, -2, -2, -3, -3)
\}.
\end{align*}
\end{example}

\begin{theorem}[{\cite[Theorem~6.3.3]{Banff}}]
\label{thm_decomposition_no}
For $\mu\in P_n$, the thin Kac supercharacter satisfies
\[
\sch\: \nabla(\mu)
 =
\sum_{\substack{\lambda\in P_n\\ \mu\in\blacktriangle(\lambda)}}\sch\: L(\lambda).
\]
\end{theorem}

Note that the weight $\eta$ space of $\nabla(\mu)$ has parity $p(\eta)$, so the chosen normalization introduces no additional signs in the decomposition formula.

\subsection{Paths of weights}
\label{subsection_paths}

For $\nu,\mu\in P_n$, write $\nu\to\mu$ if
$\mu\in\blacktriangle(\nu)\setminus\{\nu\}$. A \defin{path} $p$ from $\nu$ to $\lambda$ is a sequence
\[
\nu = \eta_0 \to \eta_1 \to \ldots \to \eta_r = \lambda.
\]
Its \defin{length} is $\ell(p) := r$. We denote the set of all such paths by $P_0(\nu,\lambda)$, including the path of length zero when $\nu = \lambda$.

The decomposition formula is triangular, so it can be inverted coefficientwise. Thus~we~obtain:

\begin{corollary}
\label{cor:path_expansion}
For every $\lambda\in P_n$,
\[
\sch\: L(\lambda)
 =
\sum_{\nu\in P_n}\ \sum_{p\in P_0(\nu,\lambda)}
(-1)^{\ell(p)}\sch\: \nabla(\nu).
\]
\end{corollary}

\begin{proof}
Let $D$ be the decomposition matrix with
\[
D_{\mu,\lambda} =
\begin{cases}
1,&\mu\in\blacktriangle(\lambda),\\
0,&\text{otherwise}.
\end{cases}
\]
Theorem~\ref{thm_decomposition_no} says $K = DS$, where $K_\mu = \sch\: \nabla(\mu)$ and $S_\lambda = \sch\: L(\lambda)$.  Write $D = I+N$, where $N$ is strictly triangular.  Coefficientwise,
\[
D^{-1} = I - N + N^2 - N^3 + \ldots.
\]
The entry $(N^r)_{\lambda,\nu}$ counts the paths
$\nu \to \ldots \to \lambda$ of length $r$. The displayed inverse is legitimate coefficientwise since at each step the beads move weakly left, with at least one moving strictly, so only finitely many paths join fixed endpoints. Applying it to $K = DS$ gives the formula.

At each weight $\eta$, only sources in the finite positive root interval between $\eta$ and $\lambda$ contribute, so the character sum is coefficientwise finite.
\end{proof}

\subsection{Ribbon diagrams}
\label{section_ribbon}

We use the Young diagrams and ribbon tilings introduced by Hwang--Kwon \cite{HK21} to model our weights and weight diagrams.
Consider the integral grid with vertices $(i,j)$, where $0\le i\le n$ and $j\in\mathbb Z$, with $i$ increasing downwards and $j$ to the right.

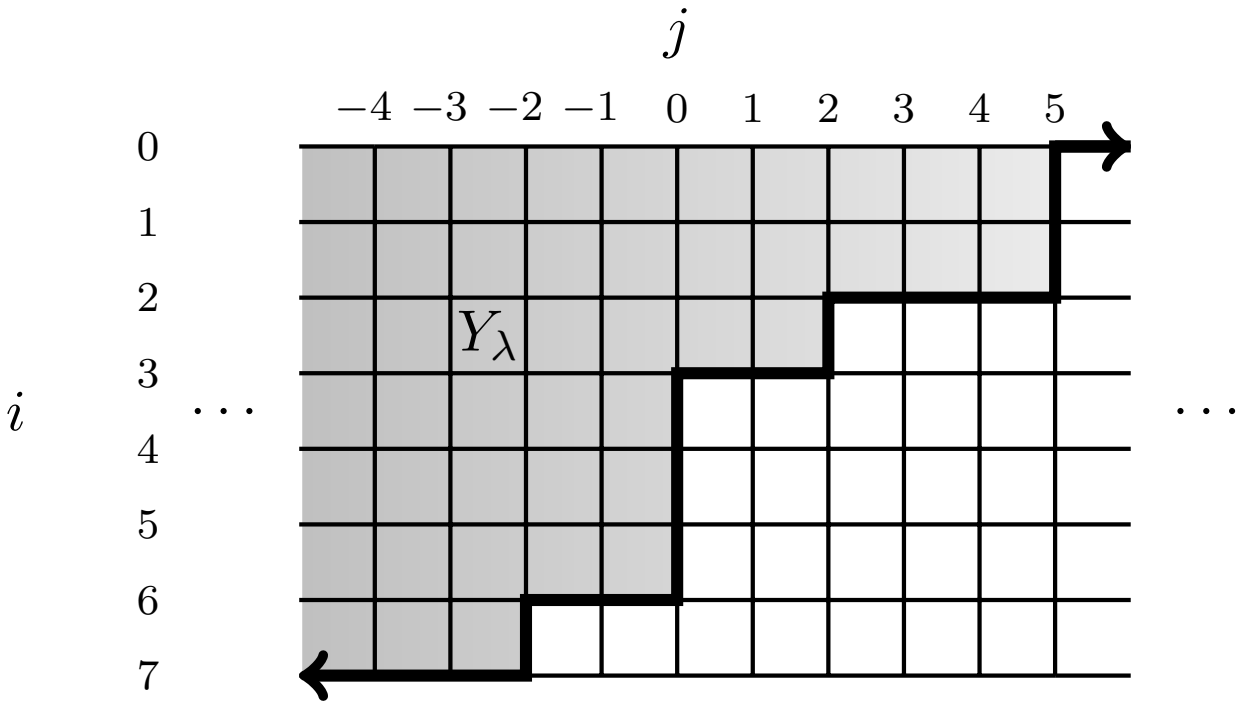
\begin{figure}[!htb]
\label{fig_0010}
\centering

\begin{tikzpicture}[scale = 0.5, decoration = {
    markings,
    mark = at position 0.5 with {\arrow{>}}}]

%\draw[thin,green] (0,0) grid (-5,7);

%\draw[thin,yellow] (0,0) grid (10,7);

\path[base shade] (-5,0) -- (-5,7) -- (5,7) -- (5,5) -- (2,5) -- (2,4) -- (0,4) -- (0,1) -- (-2,1) -- (-2,0) -- (-5,0);

\draw[line width = 0.04cm, white] (-5,0) -- (-5,7);

\node at (-4.15,7.5) {\scriptsize $-4$};

\node at (-3.15,7.5) {\scriptsize $-3$};

\node at (-2.15,7.5) {\scriptsize $-2$};

\node at (-1.15,7.5) {\scriptsize $-1$};

\node at (0,7.5) {\scriptsize $0$};

\node at (1,7.5) {\scriptsize $1$};

\node at (2,7.5) {\scriptsize $2$};

\node at (3,7.5) {\scriptsize $3$};

\node at (4,7.5) {\scriptsize $4$};

\node at (5,7.5) {\scriptsize $5$};

\node at (0,8.5) {$j$};

\node at (-7,7) {\scriptsize $0$};

\node at (-7,6) {\scriptsize $1$};

\node at (-7,5) {\scriptsize $2$};

\node at (-7,4) {\scriptsize $3$};

\node at (-7,3) {\scriptsize $4$};

\node at (-7,2) {\scriptsize $5$};

\node at (-7,1) {\scriptsize $6$};

\node at (-7,0) {\scriptsize $7$};

\node at (-8.75,3.5) {$i$};

\draw[thick] (-5,7) -- (-4,7);

\draw[thick] (-5,6) -- (-4,6);

\draw[thick] (-5,5) -- (-4,5);

\draw[thick] (-5,4) -- (-4,4);

\draw[thick] (-5,3) -- (-4,3);

\draw[thick] (-5,2) -- (-4,2);

\draw[thick] (-5,1) -- (-4,1);

\draw[thick] (-5,0) -- (-4,0);

\draw[thick] (5,7) -- (6,7);

\draw[thick] (5,6) -- (6,6);

\draw[thick] (5,5) -- (6,5);

\draw[thick] (5,4) -- (6,4);

\draw[thick] (5,3) -- (6,3);

\draw[thick] (5,2) -- (6,2);

\draw[thick] (5,1) -- (6,1);

\draw[thick] (5,0) -- (6,0);

\node at (7,3.5) {$\ldots$};

\node at (-6,3.5) {$\ldots$};

\draw[line width = 0.08cm,->] (6,7) -- (5,7) -- (5,5) -- (2,5) -- (2,4) -- (0,4) -- (0,1) -- (-2,1) -- (-2,0) -- (-5,0);

\draw[line width = 0.08cm,->] (5,7) -- (6,7);

\draw[thick] (-4,0) grid (5,7);

\node at (-2.5,4.5) {$Y_{\lambda}$};

\end{tikzpicture}

\caption{The Young diagram $Y_\lambda$ (gray), for $\lambda = (5,5,2,0,0,0,-2)$.}
\end{figure}

For $\lambda\in P_n$, let $Y_\lambda$ be the infinite Young diagram to the left of the boundary determined by $(\lambda_1,\ldots,\lambda_n)$, as in Figure~\ref{fig_0010}. Its $r$-th row ends at column $\lambda_r$ and extends infinitely to the left. Negative parts are allowed. We denote the cell in row $r$ and column $c$ by $(r,c)$.

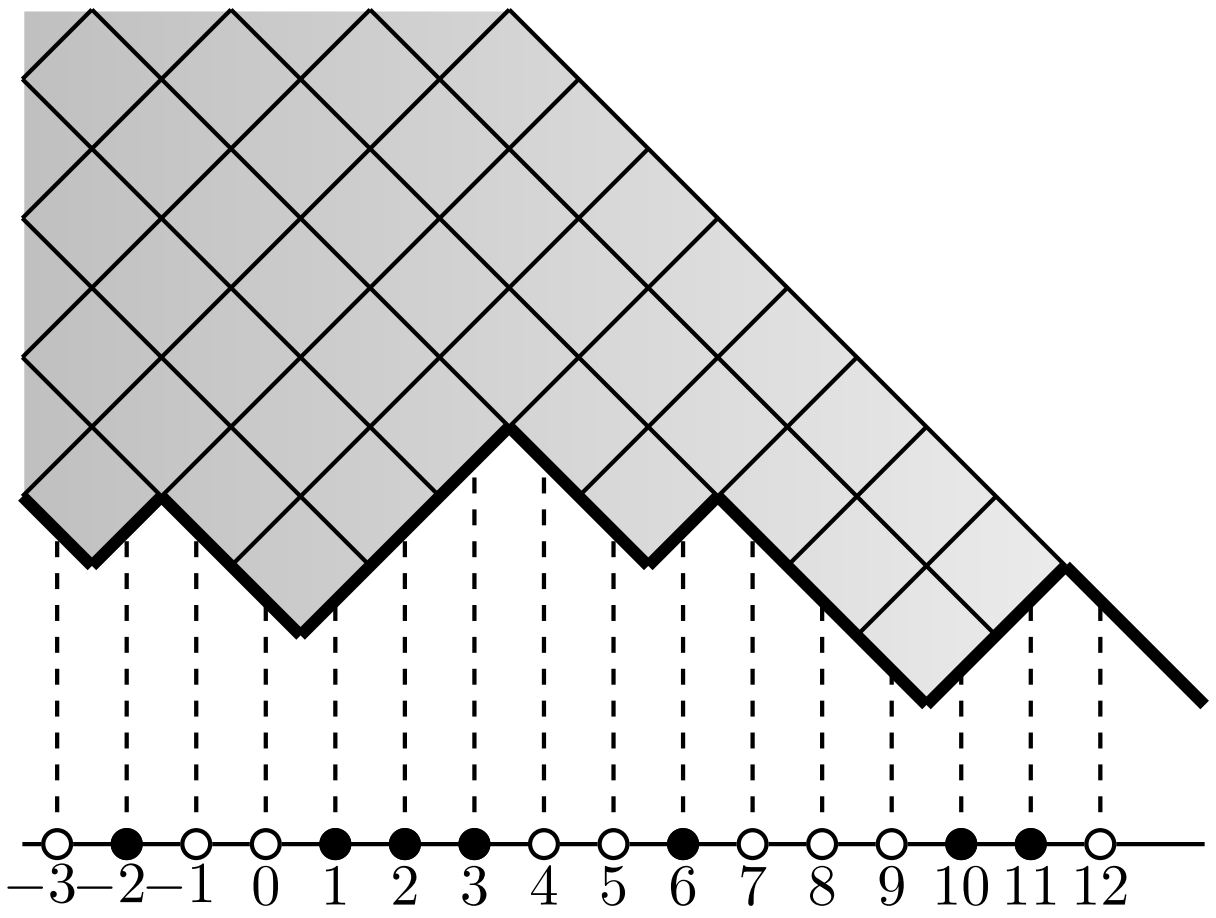
\begin{figure}[!htbp]
\label{fig_0019}
  \centering
\begin{tikzpicture}[scale = 0.46, decoration = {
    markings,
    mark = at position 0.5 with {\arrow{>}}}]

\path[base shade] (0,10) -- (7,10) -- (15,2) -- (13,0) -- (10,3) -- (9,2) -- (7,4) -- (4,1) -- (2,3) -- (1,2) -- (0,3) -- (0,10);

\draw[line width = 0.25mm,white] (0,10) -- (7,10) -- (15,2) -- (13,0) -- (10,3) -- (9,2) -- (7,4) -- (4,1) -- (2,3) -- (1,2) -- (0,3) -- (0,10);

\begin{comment}
\draw[thin,yellow] (0,0) grid (5,5);

\draw[thin,green] (5,0) grid (10,5);

\draw[thin,green] (0,5) grid (5,10);

\draw[thin,yellow] (5,5) grid (10,10);

\draw[thin,yellow] (10,0) grid (15,5);

\draw[thin,green] (10,5) grid (15,10);

\draw[thin,green] (15,0) grid (20,5);

\draw[thin,yellow] (15,5) grid (20,10);

\draw[thin,red] (0,0) grid (5,-5);

\draw[thin,gray] (5,0) grid (10,-5);

\draw[thin,red] (10,0) grid (15,-5);

\end{comment}

% \draw[thick, white] (0,10) -- (7,10);

\draw[thick] (7,10) -- (15,2);

\draw[line width = 0.08cm] (13,0) -- (15,2);

\draw[thick] (12,1) -- (14,3);

\draw[thick] (11,2) -- (13,4);

\draw[line width = 0.08cm] (9,2) -- (10,3);

\draw[thick] (10,3) -- (12,5);

\draw[thick] (8,3) -- (11,6);

\draw[line width = 0.08cm] (4,1) -- (7,4);

\draw[thick] (7,4) -- (10,7);

\draw[thick] (3,2) -- (9,8);

\draw[line width = 0.08cm] (1,2) -- (2,3);

\draw[thick] (2,3) -- (8,9);

\draw[thick] (0,3) -- (7,10);

\draw[thick] (5,10) -- (14,1);

\draw[line width = 0.08cm] (10,3) -- (13,0);

\draw[thick] (3,10) -- (10,3);

\draw[line width = 0.08cm] (7,4) -- (9,2);

\draw[thick] (1,10) -- (7,4);

\draw[thick] (0,9) -- (6,3);

\draw[thick] (0,7) -- (5,2);

\draw[line width = 0.08cm] (2,3) -- (4,1);

\draw[thick] (0,5) -- (2,3);

\draw[line width = 0.08cm] (0,3) -- (1,2);

% \draw[thick] (0,-2) -- (0,10);

\draw[thick] (0,-2) -- (17,-2);

\draw[thick] (0,5) -- (5,10);

\draw[thick] (0,7) -- (3,10);

\draw[thick] (0,9) -- (1,10);

\draw[line width = 0.08cm] (15,2) -- (17,0);

\draw[thick,dashed] (15.5,-2) -- (15.5,1.5);

\draw[thick,dashed] (14.5,-2) -- (14.5,1.5);

\draw[thick,dashed] (13.5,-2) -- (13.5,0.5);

\draw[thick,dashed] (12.5,-2) -- (12.5,0.5);

\draw[thick,dashed] (11.5,-2) -- (11.5,1.5);

\draw[thick,dashed] (10.5,-2) -- (10.5,2.5);

\draw[thick,dashed] (9.5,-2) -- (9.5,2.5);

\draw[thick,dashed] (8.5,-2) -- (8.5,2.5);

\draw[thick,dashed] (7.5,-2) -- (7.5,3.5);

\draw[thick,dashed] (6.5,-2) -- (6.5,3.5);

\draw[thick,dashed] (5.5,-2) -- (5.5,2.5);

\draw[thick,dashed] (4.5,-2) -- (4.5,1.5);

\draw[thick,dashed] (3.5,-2) -- (3.5,1.5);

\draw[thick,dashed] (2.5,-2) -- (2.5,2.5);

\draw[thick,dashed] (1.5,-2) -- (1.5,2.5);

\draw[thick,dashed] (0.5,-2) -- (0.5,2.5);

\draw[thick, white, fill] (0.7,-2) arc (0:360:0.2);

\draw[thick, black, fill = black] (1.7,-2) arc (0:360:0.2);

\draw[thick, white, fill] (2.7,-2) arc (0:360:0.2);

\draw[thick, white, fill] (3.7,-2) arc (0:360:0.2);

\draw[thick, black, fill = black] (4.7,-2) arc (0:360:0.2);

\draw[thick, black, fill = black] (5.7,-2) arc (0:360:0.2);

\draw[thick, black, fill = black] (6.7,-2) arc (0:360:0.2);

\draw[thick, white, fill] (7.7,-2) arc (0:360:0.2);

\draw[thick, white, fill] (8.7,-2) arc (0:360:0.2);

\draw[thick, black, fill = black] (9.7,-2) arc (0:360:0.2);

\draw[thick, white, fill] (10.7,-2) arc (0:360:0.2);

\draw[thick, white, fill] (11.7,-2) arc (0:360:0.2);

\draw[thick, white, fill] (12.7,-2) arc (0:360:0.2);

\draw[thick, black, fill = black] (13.7,-2) arc (0:360:0.2);

\draw[thick, black, fill = black] (14.7,-2) arc (0:360:0.2);

\draw[thick, white, fill] (15.7,-2) arc (0:360:0.2);

\draw[thick] (0.7,-2) arc (0:360:0.2);

\draw[thick] (1.7,-2) arc (0:360:0.2);

\draw[thick] (2.7,-2) arc (0:360:0.2);

\draw[thick] (3.7,-2) arc (0:360:0.2);

\draw[thick] (4.7,-2) arc (0:360:0.2);

\draw[thick] (5.7,-2) arc (0:360:0.2);

\draw[thick] (6.7,-2) arc (0:360:0.2);

\draw[thick] (7.7,-2) arc (0:360:0.2);

\draw[thick] (8.7,-2) arc (0:360:0.2);

\draw[thick] (9.7,-2) arc (0:360:0.2);

\draw[thick] (10.7,-2) arc (0:360:0.2);

\draw[thick] (11.7,-2) arc (0:360:0.2);

\draw[thick] (12.7,-2) arc (0:360:0.2);

\draw[thick] (13.7,-2) arc (0:360:0.2);

\draw[thick] (14.7,-2) arc (0:360:0.2);

\draw[thick] (15.7,-2) arc (0:360:0.2);

\node at (0.25,-2.6) {$-3$};

\node at (1.25,-2.6) {$-2$};

\node at (2.25,-2.6) {$-1$};

\node at (3.5,-2.6) {$0$};

\node at (4.5,-2.6) {$1$};

\node at (5.5,-2.6) {$2$};

\node at (6.5,-2.6) {$3$};

\node at (7.5,-2.6) {$4$};

\node at (8.5,-2.6) {$5$};

\node at (9.5,-2.6) {$6$};

\node at (10.5,-2.6) {$7$};

\node at (11.5,-2.6) {$8$};

\node at (12.5,-2.6) {$9$};

\node at (13.5,-2.6) {$10$};

\node at (14.5,-2.6) {$11$};

\node at (15.5,-2.6) {$12$};

\end{tikzpicture}
  \caption{A bijective correspondence between $Y_\lambda$ and $d_\lambda$.}
\end{figure}

The boundary records the right endpoint $\lambda_r$ of each row. The corresponding bead positions are $\lambda_r+n-r$. This gives a bijection between Young diagrams and weight diagrams, as illustrated in Figure~\ref{fig_0019}.
For $\lambda,\mu\in P_n$ with $Y_\mu\subset Y_\lambda$, we let $Y_{\lambda/\mu} = Y_{\lambda}\setminus Y_\mu$, the associated skew diagram.

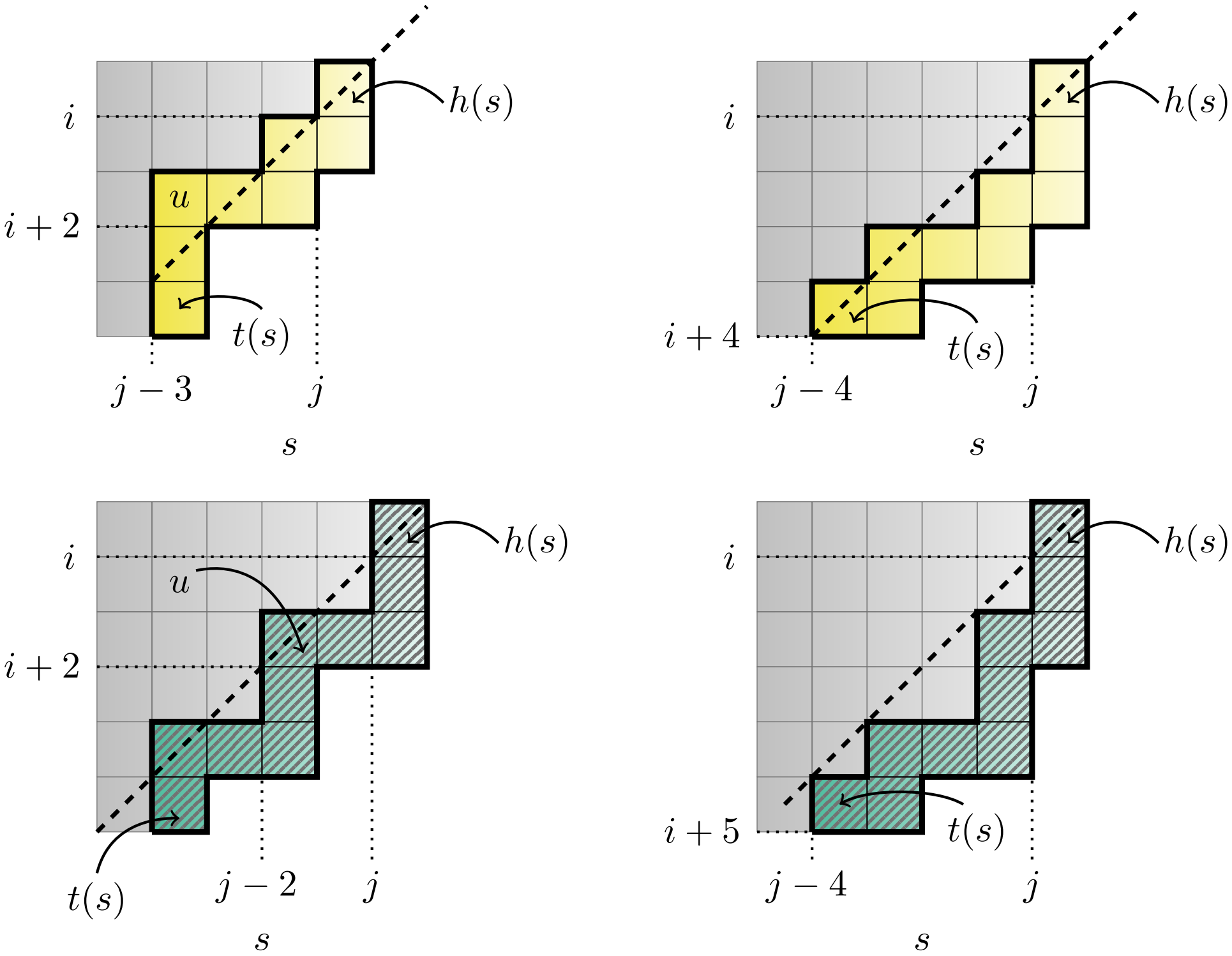
\begin{figure}[!htb]
\label{fig_0017}
\centering
\begin{tikzpicture}[scale = 0.57]

%%%%%%%%%%%%%%%%%%%%%%%%%%%%%%%%%%%%%%%%%%%%%%%%%%%%%%%%%

\begin{scope}[shift = {(0,0)}]

\path[base shade]
  (-1,0) rectangle (0,1)
  (-1,1) rectangle (0,2)
  (-1,2) rectangle (0,3)
  (-1,3) rectangle (2,4)
  (-1,4) rectangle (3,5);

\draw[black!55,line width = 0.25pt] (-1,0) rectangle (0,1);

\draw[black!55,line width = 0.25pt] (-1,1) rectangle (0,2);

\draw[black!55,line width = 0.25pt] (-1,2) rectangle (0,3);

\draw[black!55,line width = 0.25pt] (-1,3) rectangle (0,4);

\draw[black!55,line width = 0.25pt] (0,3) rectangle (1,4);

\draw[black!55,line width = 0.25pt] (1,3) rectangle (2,4);

\draw[black!55,line width = 0.25pt] (-1,4) rectangle (0,5);

\draw[black!55,line width = 0.25pt] (0,4) rectangle (1,5);

\draw[black!55,line width = 0.25pt] (1,4) rectangle (2,5);

\draw[black!55,line width = 0.25pt] (2,4) rectangle (3,5);

\path[tile yellow] (0,0) -- (1,0) -- (1,2) -- (3,2) -- (3,2) -- (3,3) -- (4,3) -- (4,5) -- (3,5) -- (3,4) -- (2,4) -- (2,3) -- (0,3) -- (0,0);

\draw[black!55,line width = 0.25pt] (0,0) rectangle (1,1);

\draw[black!55,line width = 0.25pt] (0,1) rectangle (1,2);

\draw[black!55,line width = 0.25pt] (0,2) rectangle (1,3);

\draw[black!55,line width = 0.25pt] (1,2) rectangle (2,3);

\draw[black!55,line width = 0.25pt] (2,2) rectangle (3,3);

\draw[black!55,line width = 0.25pt] (2,3) rectangle (3,4);

\draw[black!55,line width = 0.25pt] (3,3) rectangle (4,4);

\draw[black!55,line width = 0.25pt] (3,4) rectangle (4,5);

%\draw[thin,yellow] (0,0) grid (6,6);

\draw[thin] (0,1) -- (1,1);

\draw[thin] (0,2) -- (1,2);

\draw[thin] (1,2) -- (1,3);

\draw[thin] (2,2) -- (2,3);

\draw[thin] (3,3) -- (3,4);

\draw[thin] (2,3) -- (3,3);

\draw[thin] (3,4) -- (4,4);

\draw[thick,dashed, line width = 0.45mm] (0,1) -- (5,6);

\draw[ribbon outline, line width = 0.06cm] (0,0) -- (1,0) -- (1,2) -- (3,2) -- (3,2) -- (3,3) -- (4,3) -- (4,5) -- (3,5) -- (3,4) -- (2,4) -- (2,3) -- (0,3) -- (0,0);

\node at (6,4.25) {$h(s)$};

\node at (0.5,2.5) {$u$};

\draw[thick,<-] (3.65,4.25) .. controls (4.15,4.75) and (4.8,4.75) .. (5.3,4.25);

\node at (2,0) {$t(s)$};

\node at (2.5,-2) {$s$};

\node at (-1.5,4) {$i$};

\node at (3,-1) {$j$};

\draw[thick,dotted] (-1,4) -- (2,4);

\draw[thick,dotted] (3,-0.5) -- (3,2);

\node at (-2,2) {$i+2$};

\draw[thick,dotted] (-1,2) -- (0,2);

\node at (0,-1) {$j-3$};

\draw[thick,dotted] (0,-0.5) -- (0,0);

\draw[thick,<-] (0.5,0.5) .. controls (0.75,0.8) and (1.75,0.8) .. (2,0.5);

\end{scope}

%%%%%%%%%%%%%%%%%%%%%%%%%%%%%%%%%%%%%%%%%%%%%%%%%%%%%%%%%

\begin{scope}[shift = {(12,0)}]

\path[base shade]
  (-1,0) rectangle (0,1)
  (-1,1) rectangle (1,2)
  (-1,2) rectangle (3,3)
  (-1,3) rectangle (4,4)
  (-1,4) rectangle (4,5);

\draw[black!55,line width = 0.25pt] (-1,0) rectangle (0,1);

\draw[black!55,line width = 0.25pt] (-1,1) rectangle (0,2);

\draw[black!55,line width = 0.25pt] (0,1) rectangle (1,2);

\draw[black!55,line width = 0.25pt] (-1,2) rectangle (0,3);

\draw[black!55,line width = 0.25pt] (0,2) rectangle (1,3);

\draw[black!55,line width = 0.25pt] (1,2) rectangle (2,3);

\draw[black!55,line width = 0.25pt] (2,2) rectangle (3,3);

\draw[black!55,line width = 0.25pt] (-1,3) rectangle (0,4);

\draw[black!55,line width = 0.25pt] (0,3) rectangle (1,4);

\draw[black!55,line width = 0.25pt] (1,3) rectangle (2,4);

\draw[black!55,line width = 0.25pt] (2,3) rectangle (3,4);

\draw[black!55,line width = 0.25pt] (3,3) rectangle (4,4);

\draw[black!55,line width = 0.25pt] (-1,4) rectangle (0,5);

\draw[black!55,line width = 0.25pt] (0,4) rectangle (1,5);

\draw[black!55,line width = 0.25pt] (1,4) rectangle (2,5);

\draw[black!55,line width = 0.25pt] (2,4) rectangle (3,5);

\draw[black!55,line width = 0.25pt] (3,4) rectangle (4,5);

\path[tile yellow] (0,0) -- (2,0) -- (2,1) -- (4,1) -- (4,2) -- (5,2) -- (5,5) -- (4,5) -- (4,3) -- (3,3) -- (3,2) -- (1,2) -- (1,1) -- (0,1) -- (0,0);

\draw[black!55,line width = 0.25pt] (0,0) rectangle (1,1);

\draw[black!55,line width = 0.25pt] (1,0) rectangle (2,1);

\draw[black!55,line width = 0.25pt] (1,1) rectangle (2,2);

\draw[black!55,line width = 0.25pt] (2,1) rectangle (3,2);

\draw[black!55,line width = 0.25pt] (3,1) rectangle (4,2);

\draw[black!55,line width = 0.25pt] (3,2) rectangle (4,3);

\draw[black!55,line width = 0.25pt] (4,2) rectangle (5,3);

\draw[black!55,line width = 0.25pt] (4,3) rectangle (5,4);

\draw[black!55,line width = 0.25pt] (4,4) rectangle (5,5);

%\draw[thin,yellow] (0,0) grid (6,6);

\draw[thin] (0,1) -- (1,1);

\draw[thin] (1,0) -- (1,1);

\draw[thin] (1,1) -- (2,1);

\draw[thin] (2,1) -- (2,2);

\draw[thin] (3,1) -- (3,2);

\draw[thin] (3,2) -- (4,2);

\draw[thin] (4,2) -- (4,3);

\draw[thin] (4,3) -- (5,3);

\draw[thin] (4,4) -- (5,4);

\draw[thick,dashed, line width = 0.45mm] (0,0) -- (6,6);

\draw[ribbon outline, line width = 0.06cm] (0,0) -- (2,0) -- (2,1) -- (4,1) -- (4,2) -- (5,2) -- (5,5) -- (4,5) -- (4,3) -- (3,3) -- (3,2) -- (1,2) -- (1,1) -- (0,1) -- (0,0);

\node at (3,-2) {$s$};

\node at (7,4.25) {$h(s)$};

\begin{scope}[shift = {(1,0)}]

\draw[thick,<-] (3.65,4.25) .. controls (4.15,4.75) and (4.8,4.75) .. (5.3,4.25);

\end{scope}

\node at (3.0,-0.25) {$t(s)$};

\draw[thick,<-] (0.75,0.25) .. controls (1,0.8) and (2.75,0.8) .. (3.0,0.25);

\node at (-1.5,4) {$i$};

\node at (4,-1) {$j$};

\draw[thick,dotted] (-1,4) -- (4,4);

\draw[thick,dotted] (4,-0.5) -- (4,2);

\node at (-2,0) {$i+4$};

\node at (0,-1) {$j-4$};

\draw[thick,dotted] (-1,0) -- (0,0);

\draw[thick,dotted] (0,-0.5) -- (0,0);

\end{scope}

%%%%%%%%%%%%%%%%%%%%%%%%%%%%%%%%%%%%%%%%%%%%%%%%%%%%%%%%%

\begin{scope}[shift = {(-1,-9)}]

\path[base shade]
  (0,0) rectangle (1,1)
  (0,1) rectangle (1,2)
  (0,2) rectangle (3,3)
  (0,3) rectangle (3,4)
  (0,4) rectangle (5,5)
  (0,5) rectangle (5,6);

\draw[black!55,line width = 0.25pt] (0,0) rectangle (1,1);

\draw[black!55,line width = 0.25pt] (0,1) rectangle (1,2);

\draw[black!55,line width = 0.25pt] (0,2) rectangle (1,3);

\draw[black!55,line width = 0.25pt] (1,2) rectangle (2,3);

\draw[black!55,line width = 0.25pt] (2,2) rectangle (3,3);

\draw[black!55,line width = 0.25pt] (0,3) rectangle (1,4);

\draw[black!55,line width = 0.25pt] (1,3) rectangle (2,4);

\draw[black!55,line width = 0.25pt] (2,3) rectangle (3,4);

\draw[black!55,line width = 0.25pt] (0,4) rectangle (1,5);

\draw[black!55,line width = 0.25pt] (1,4) rectangle (2,5);

\draw[black!55,line width = 0.25pt] (2,4) rectangle (3,5);

\draw[black!55,line width = 0.25pt] (3,4) rectangle (4,5);

\draw[black!55,line width = 0.25pt] (4,4) rectangle (5,5);

\draw[black!55,line width = 0.25pt] (0,5) rectangle (1,6);

\draw[black!55,line width = 0.25pt] (1,5) rectangle (2,6);

\draw[black!55,line width = 0.25pt] (2,5) rectangle (3,6);

\draw[black!55,line width = 0.25pt] (3,5) rectangle (4,6);

\draw[black!55,line width = 0.25pt] (4,5) rectangle (5,6);

\path[tile green] (1,0) -- (2,0) -- (2,1) -- (4,1) -- (4,3) -- (6,3) -- (6,6) -- (5,6) -- (5,4) -- (3,4) -- (3,2) -- (1,2) -- (1,0);

\path[ribbon hatch] (1,0) -- (2,0) -- (2,1) -- (4,1) -- (4,3) -- (6,3) -- (6,6) -- (5,6) -- (5,4) -- (3,4) -- (3,2) -- (1,2) -- (1,0);

\draw[black!55,line width = 0.25pt] (1,0) rectangle (2,1);

\draw[black!55,line width = 0.25pt] (1,1) rectangle (2,2);

\draw[black!55,line width = 0.25pt] (2,1) rectangle (3,2);

\draw[black!55,line width = 0.25pt] (3,1) rectangle (4,2);

\draw[black!55,line width = 0.25pt] (3,2) rectangle (4,3);

\draw[black!55,line width = 0.25pt] (3,3) rectangle (4,4);

\draw[black!55,line width = 0.25pt] (4,3) rectangle (5,4);

\draw[black!55,line width = 0.25pt] (5,3) rectangle (6,4);

\draw[black!55,line width = 0.25pt] (5,4) rectangle (6,5);

\draw[black!55,line width = 0.25pt] (5,5) rectangle (6,6);

%\draw[thin,yellow] (0,0) grid (6,6);

\draw[thin] (1,1) -- (2,1);

\draw[thin] (2,1) -- (2,2);

\draw[thin] (3,1) -- (3,2);

\draw[thin] (3,2) -- (4,2);

\draw[thin] (3,3) -- (4,3);

\draw[thin] (4,3) -- (4,4);

\draw[thin] (5,3) -- (5,4);

\draw[thin] (5,4) -- (6,4);

\draw[thin] (5,5) -- (6,5);

\draw[thick,dashed, line width = 0.45mm] (0,0) -- (6,6);

\draw[ribbon outline, line width = 0.06cm] (1,0) -- (2,0) -- (2,1) -- (4,1) -- (4,3) -- (6,3) -- (6,6) -- (5,6) -- (5,4) -- (3,4) -- (3,2) -- (1,2) -- (1,0);

\node at (3,-2) {$s$};

\node at (8,5.25) {$h(s)$};

\begin{scope}[shift = {(2,1)}]
\draw[thick,<-] (3.65,4.25) .. controls (4.15,4.75) and (4.8,4.75) .. (5.3,4.25);

\end{scope}

\node at (0,-1.25) {$t(s)$};

\begin{scope}[shift = {(-0.5,-0.25)}]
\draw[thick,->] (0.5,-0.5) .. controls (0.75,0.5) and (1.75,0.5) .. (2.0,0.5);

\end{scope}

\node at (-0.5,5) {$i$};

\node at (5,-1) {$j$};

\draw[thick,dotted] (0,5) -- (5,5);

\draw[thick,dotted] (5,-0.5) -- (5,3);

\node at (-1,3) {$i+2$};

\node at (2.90,-1) {$j-2$};

\node at (1.5,4.5) {$u$};

\draw[thick,->] (1.8,4.75) .. controls (2.3,4.85) and (3.25,4.85) .. (3.75,3.25);

\draw[thick,dotted] (0,3) -- (3,3);

\draw[thick,dotted] (3,-0.5) -- (3,1);

\end{scope}

%%%%%%%%%%%%%%%%%%%%%%%%%%%%%%%%%%%%%%%%%%%%%%%%%%%%%%%%%

\begin{scope}[shift = {(11,-9)}]

\path[base shade]
  (0,0) rectangle (1,1)
  (0,1) rectangle (2,2)
  (0,2) rectangle (4,3)
  (0,3) rectangle (4,4)
  (0,4) rectangle (5,5)
  (0,5) rectangle (5,6);

\draw[black!55,line width = 0.25pt] (0,0) rectangle (1,1);

\draw[black!55,line width = 0.25pt] (0,1) rectangle (1,2);

\draw[black!55,line width = 0.25pt] (1,1) rectangle (2,2);

\draw[black!55,line width = 0.25pt] (0,2) rectangle (1,3);

\draw[black!55,line width = 0.25pt] (1,2) rectangle (2,3);

\draw[black!55,line width = 0.25pt] (2,2) rectangle (3,3);

\draw[black!55,line width = 0.25pt] (3,2) rectangle (4,3);

\draw[black!55,line width = 0.25pt] (0,3) rectangle (1,4);

\draw[black!55,line width = 0.25pt] (1,3) rectangle (2,4);

\draw[black!55,line width = 0.25pt] (2,3) rectangle (3,4);

\draw[black!55,line width = 0.25pt] (3,3) rectangle (4,4);

\draw[black!55,line width = 0.25pt] (0,4) rectangle (1,5);

\draw[black!55,line width = 0.25pt] (1,4) rectangle (2,5);

\draw[black!55,line width = 0.25pt] (2,4) rectangle (3,5);

\draw[black!55,line width = 0.25pt] (3,4) rectangle (4,5);

\draw[black!55,line width = 0.25pt] (4,4) rectangle (5,5);

\draw[black!55,line width = 0.25pt] (0,5) rectangle (1,6);

\draw[black!55,line width = 0.25pt] (1,5) rectangle (2,6);

\draw[black!55,line width = 0.25pt] (2,5) rectangle (3,6);

\draw[black!55,line width = 0.25pt] (3,5) rectangle (4,6);

\draw[black!55,line width = 0.25pt] (4,5) rectangle (5,6);

\path[tile green] (1,0) -- (3,0) -- (3,1) -- (4,1) -- (5,1) -- (5,3) -- (6,3) -- (6,6) -- (5,6) -- (5,4) -- (4,4) -- (4,2) -- (2,2) -- (2,1) -- (1,1) -- (1,0);

\path[ribbon hatch] (1,0) -- (3,0) -- (3,1) -- (4,1) -- (5,1) -- (5,3) -- (6,3) -- (6,6) -- (5,6) -- (5,4) -- (4,4) -- (4,2) -- (2,2) -- (2,1) -- (1,1) -- (1,0);

\draw[black!55,line width = 0.25pt] (1,0) rectangle (2,1);

\draw[black!55,line width = 0.25pt] (2,0) rectangle (3,1);

\draw[black!55,line width = 0.25pt] (2,1) rectangle (3,2);

\draw[black!55,line width = 0.25pt] (3,1) rectangle (4,2);

\draw[black!55,line width = 0.25pt] (4,1) rectangle (5,2);

\draw[black!55,line width = 0.25pt] (4,2) rectangle (5,3);

\draw[black!55,line width = 0.25pt] (4,3) rectangle (5,4);

\draw[black!55,line width = 0.25pt] (5,3) rectangle (6,4);

\draw[black!55,line width = 0.25pt] (5,4) rectangle (6,5);

\draw[black!55,line width = 0.25pt] (5,5) rectangle (6,6);

%\draw[thin,yellow] (0,0) grid (6,6);

\draw[thin] (2,0) -- (2,1);

\draw[thin] (2,1) -- (3,1);

\draw[thin] (3,1) -- (3,2);

\draw[thin] (4,1) -- (4,2);

\draw[thin] (4,2) -- (5,2);

\draw[thin] (4,3) -- (5,3);

\draw[thin] (5,3) -- (5,4);

\draw[thin] (5,4) -- (6,4);

\draw[thin] (5,5) -- (6,5);

\draw[thick,dashed, line width = 0.45mm] (0.5,0.5) -- (6,6);

\draw[ribbon outline, line width = 0.06cm] (1,0) -- (3,0) -- (3,1) -- (4,1) -- (5,1) -- (5,3) -- (6,3) -- (6,6) -- (5,6) -- (5,4) -- (4,4) -- (4,2) -- (2,2) -- (2,1) -- (1,1) -- (1,0);

\node at (3,-2) {$s$};

\node at (8,5.25) {$h(s)$};

\begin{scope}[shift = {(2,1)}]
\draw[thick,<-] (3.65,4.25) .. controls (4.15,4.75) and (4.8,4.75) .. (5.3,4.25);

\end{scope}

\node at (4.0,0.0) {$t(s)$};

\draw[thick,<-] (1.5,0.5) .. controls (2,0.8) and (3.25,0.8) .. (3.75,0.5);

\node at (-0.5,5) {$i$};

\node at (5,-1) {$j$};

\draw[thick,dotted] (0,5) -- (5,5);

\draw[thick,dotted] (5,-0.5) -- (5,3);

\node at (-1,0) {$i+5$};

\node at (0.90,-1) {$j-4$};

\draw[thick,dotted] (0,0) -- (1,0);

\draw[thick,dotted] (1,-0.5) -- (1,0);

\end{scope}

%%%%%%%%%%%%%%%%%%%%%%%%%%%%%%%%%%%%%%%%%%%%%%%%%%%%%%%%%

\end{tikzpicture}
\caption{Dashed lines mark diagonals of constant residue. The two orange candidates in the top row are invalid: $d(u)<d(h(s))$ on the left, and $d(h(s)) = d(t(s))$ on the right. The two blue, hatched candidates below are $\blacktriangle$-ribbons. Gray cells form the base diagrams. All candidates have bold outlines.}
\end{figure}

Let $u$ be a cell in the grid. Its \defin{residue} is $d(u) := i+j$,
where $(i,j)$ are the coordinates of the southwest corner of $u$. Cells on the same diagonal have the same residue. See Figure~\ref{fig_0017}.

A \defin{ribbon} is a skew diagram $s$ which is connected and contains no $2\times 2$ array of cells (see Figure~\ref{fig_0017}).
We denote by $h(s)$ the northeast cell of $s$ and by $t(s)$ the southwest cell of $s$.
A ribbon $s$ is called a \defin{$\blacktriangle$-ribbon} if its cells lie weakly below the diagonal through its head and its tail lies on the next parallel diagonal below it. Equivalently, $d(h(s))+1 = d(t(s))$ and $d(h(s))\le d(u)$ for every cell $u\in s$.
A $\blacktriangle$-ribbon has height one more than its width, so it has at most $n$ rows and $n-1$ columns.
The lower two examples in Figure~\ref{fig_0017} are $\blacktriangle$-ribbons, while the upper two are not. A \defin{vertical domino} is a ribbon consisting of two cells in one column.

\begin{lemma}[{\cite[Section~3.1]{HK21}}]
\label{lem:bead_ribbon_independent}
Let $b\in c_\lambda$ and $c<b$ with $c\notin c_\lambda$, and obtain $\mu$ by replacing the bead $b$ by $c$ and reordering. Then $Y_{\lambda/\mu}$ is a ribbon. The move $b\to c$ corresponds to an element of $\overset{\leftarrow b}{\blacktriangle}(\lambda)$ if and only if this ribbon is a $\blacktriangle$-ribbon.
\end{lemma}

Indeed, occupied positions and empty slots give downward and leftward boundary steps, respectively, so the bead count condition after~\eqref{eqn_allowed_left_jumps} translates directly into the diagonal condition defining a $\blacktriangle$-ribbon.

\begin{example}
\label{ex_bd_ribbons_2}
Continuing Example~\ref{ex_bd_ribbons},
let $b_1$ and $b_2$ denote the beads at positions $3$ and $11$, respectively, in the weight diagram $d_\lambda$ in Example~\ref{ex_running_ex}.
When we move $b_2$ to the position $9$, we obtain $\nu^{\rho} = (10,9,6,3,2,1,-2)$ and the generalized partition $\nu = (4,4,2,0,0,0,-2)$.
Next, when we move $b_1$ to the position $-3$, we obtain
$\mu^{\rho} = (10,9,6,2,1,-2,-3)$
and the generalized partition
$\mu = (4,4,2,-1,-1,-3,-3)$.
Thus, $\lambda \rightarrow \nu\rightarrow \mu$. The diagrams below identify the bead moves with the ribbons $D = Y_{\lambda/\nu}$ and $R = Y_{\nu/\mu}$. The base diagram $Y_\mu$ is gray.

\par\medskip
\noindent\begin{minipage}{\linewidth}
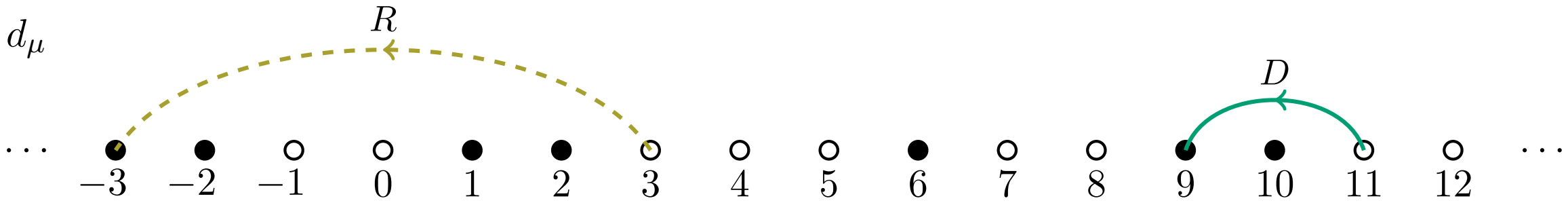
\centering
\begin{tikzpicture}[scale = 0.435,decoration = {
    markings,
    mark = at position 0.5 with {\arrow{>}}}]

\begin{scope}[shift = {(0,0)}]
% \draw[thin,yellow] (0,0) grid (5,4);

% \draw[thin,green] (5,0) grid (10,4);

\node at (-10,0) {$\ldots$};

\draw[thick,fill = black] (-7.8,0) arc (0:360:2.0mm);

\draw[thick,fill = black] (-5.8,0) arc (0:360:2.0mm);

\draw[thick] (-3.8,0) arc (0:360:2.0mm);

\draw[thick] (-1.8,0) arc (0:360:2.0mm);

\draw[thick,fill = black] (0.2,0) arc (0:360:2.0mm);

\draw[thick,fill = black] (2.2,0) arc (0:360:2.0mm);

\draw[thick] (4.2,0) arc (0:360:2.0mm);

\draw[thick] (6.2,0) arc (0:360:2.0mm);

\draw[thick] (8.2,0) arc (0:360:2.0mm);

\draw[thick,fill = black] (10.2,0) arc (0:360:2.0mm);

\draw[thick] (12.2,0) arc (0:360:2.0mm);

\draw[thick] (14.2,0) arc (0:360:2.0mm);

\draw[thick,fill = black] (16.2,0) arc (0:360:2.0mm);

\draw[thick,fill = black] (18.2,0) arc (0:360:2.0mm);

\draw[thick] (20.2,0) arc (0:360:2.0mm);

\draw[thick] (22.2,0) arc (0:360:2.0mm);

\draw[line width = 0.40mm, ribbonyellow!70!black,dashed,postaction = {decorate}] (4,0) .. controls (2,3) and (-6,3) .. (-8,0);

\node[ribbon label,fill = white,fill opacity = 0.95,text opacity = 1] at (-2,2.95) {$R$};

\draw[line width = 0.40mm, ribbongreen,postaction = {decorate}] (20,0) .. controls (19.50,1.5) and (16.50,1.5) .. (16,0);

\node[ribbon label,fill = white,fill opacity = 0.95,text opacity = 1] at (18,1.75) {$D$};

\node at (-8.30,-0.75) {$-3$};

\node at (-6.30,-0.75) {$-2$};

\node at (-4.30,-0.75) {$-1$};

\node at (-2,-0.75) {$0$};

\node at (0,-0.75) {$1$};

\node at (2,-0.75) {$2$};

\node at (4,-0.75) {$3$};

\node at (6,-0.75) {$4$};

\node at (8,-0.75) {$5$};

\node at (10,-0.75) {$6$};

\node at (12,-0.75) {$7$};

\node at (14,-0.75) {$8$};

\node at (16,-0.75) {$9$};

\node at (18,-0.75) {$10$};

\node at (20,-0.75) {$11$};

\node at (22,-0.75) {$12$};

\node at (24,0) {$\ldots$};

\node at (-10,2.5) {$d_{\mu}$};

\end{scope}

\end{tikzpicture}
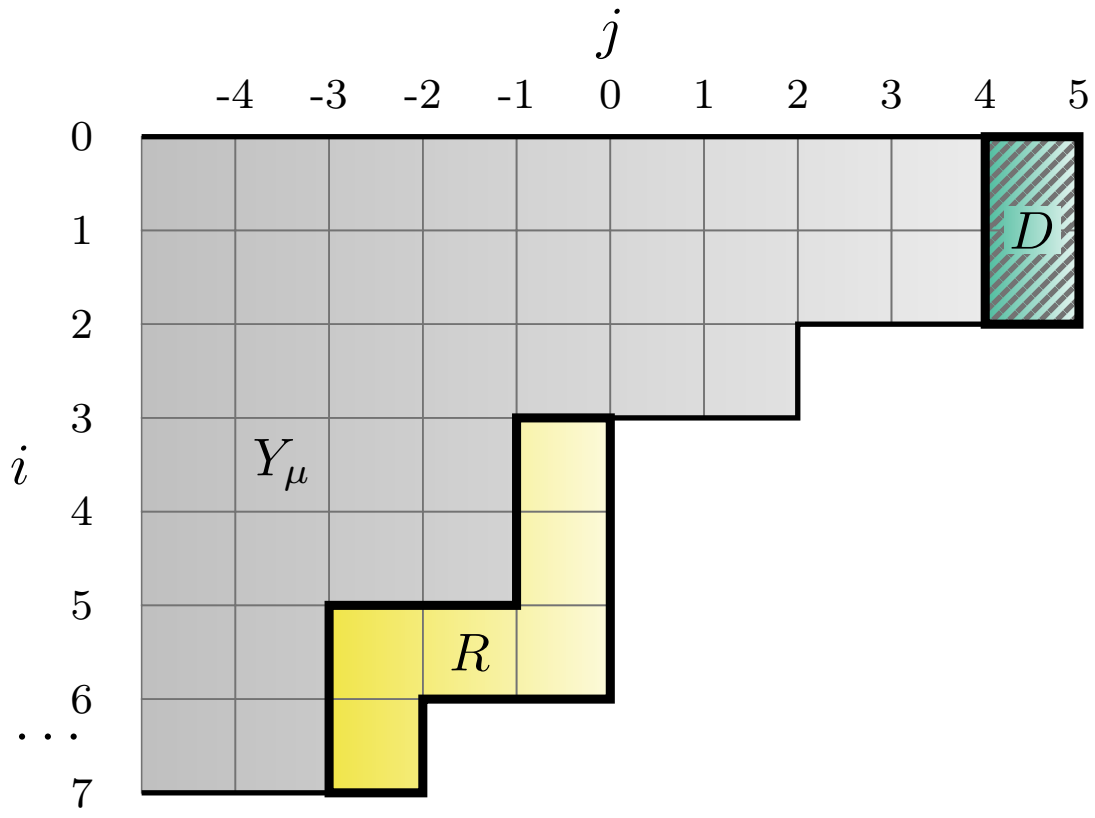
\par\smallskip
\begin{tikzpicture}[x = 0.62cm,y = 0.62cm]
  % The base weight is mu.  The two colored pieces are added to it.
  \shadebase{-5}{1/4,2/4,3/2,4/-1,5/-1,6/-3,7/-3}
  \shadetile{green}{(4,0) rectangle (5,-2)}
  \path[ribbon hatch] (4,0) rectangle (5,-2);

  \shadetile{yellow}{
    (-1,-3)--(0,-3)--(0,-6)--(-2,-6)--(-2,-7)--(-3,-7)--(-3,-5)--(-1,-5)--cycle}
  \foreach \row/\endpoint in {1/5,2/5,3/2,4/0,5/0,6/0,7/-2} {
    \foreach \col in {-4,...,\endpoint} {
      \draw[black!55,line width = 0.3pt]
        (\col-1,-\row) rectangle (\col,1-\row);

    }
  }
  \draw[ribbon outline, line width = 0.06cm] (4,0) rectangle (5,-2);

  \draw[ribbon outline, line width = 0.06cm]
    (-1,-3)--(0,-3)--(0,-6)--(-2,-6)--(-2,-7)--(-3,-7)--(-3,-5)--(-1,-5)--cycle;

  \draw[black,line width = 1pt]
    (-5,0)--(5,0)--(5,-2)--(2,-2)--(2,-3)--(0,-3)--(0,-6)--(-2,-6)--(-2,-7)--(-5,-7);

  \foreach \i in {0,...,7} {
    \node[font = \scriptsize,anchor = east] at (-5.3,-\i) {\i};

  }
  \foreach \j in {-4,...,5} {
    \node[font = \scriptsize] at (\j,0.45) {\j};

  }
  \node at (-6.3,-3.5) {$i$};

  \node at (0,1.1) {$j$};

  \node at (-6,-6.4) {$\ldots$};

  \node[ribbon label,on tile = green] at (4.5,-1) {$D$};

  \node[ribbon label,on tile = yellow] at (-1.5,-5.5) {$R$};

  \node[font = \small] at (-3.5,-3.5) {$Y_\mu$};

\end{tikzpicture}
\end{minipage}
\par\medskip

The process \(\lambda\rightarrow\mu\) removes the two \(\blacktriangle\)-ribbons $D,R$ from \(Y_\lambda\). Read backwards as additions from $\mu$ to $\lambda$, the sequence numbers $R$ by $1$ and $D$ by $2$. Choosing both bead moves in one step gives the same underlying tiling with both ribbons numbered $1$.

\end{example}

\subsection{Tilings and ordered tilings}
\label{subsec:tiling_precedence}
A \defin{tiling} $T$ of $Y_{\nu/\lambda}$ is a covering by disjoint $\blacktriangle$-ribbons whose tiles can be added to $Y_\lambda$, one at a time, through dominant intermediate diagrams. We write $|T|$ for its number of ribbons and $\nu(T) = \nu$ for its \defin{endpoint}.

For disjoint ribbons $S,T$, say that $S$ \defin{wraps} $T$ when $S\cup T$ is a skew diagram and $S$ contains the cells immediately to the right of $h(T)$ and immediately below $t(T)$. A tiling is \defin{nonwrapping} if no two of its tiles have this relation.

\begin{figure}[!htb]
\label{fig:ordered_tiling_examples}
\centering
\tikzset{every picture/.append style = {scale = 1.15}}
\begin{tikzpicture}[x = 0.59cm,y = 0.59cm]
  \node[font = \small\bfseries] at (2,1.0) {Independent};

  \ribbonindependentexample{1}{1}
  \node[font = \footnotesize] at (2,-4.53) {$\lambda = (3,3,1,1)$};

  \node[font = \footnotesize] at (2,-5.15) {$f(A) = f(B)$ is allowed};

  \begin{scope}[shift = {(7.8,0)}]
    \node[font = \small\bfseries] at (2,1.0) {Touching, no wrapping};

    \begin{scope}[shift = {(0.5,0)}]
      \ribbonexamplebase{1/2,2/2,3/2,4/2}
      \shadetile{green}{(2,0) rectangle (3,-2)}
      \path[ribbon hatch] (2,0) rectangle (3,-2);

      \draw[black!55,line width = 0.3pt] (2,-1)--(3,-1);

      \draw[ribbon outline, line width = 0.06cm] (2,0) rectangle (3,-2);

      \shadetile{yellow}{(2,-2) rectangle (3,-4)}
      \draw[black!55,line width = 0.3pt] (2,-3)--(3,-3);

      \draw[ribbon outline, line width = 0.06cm] (2,-2) rectangle (3,-4);

      \draw[black,line width = 1pt] (0,0) rectangle (3,-4);

      \node[ribbon label,font = \scriptsize,ribbon A label] at (2.5,-1) {$A:1$};

      \node[ribbon label,font = \scriptsize,ribbon B label] at (2.5,-3) {$B:2$};

    \end{scope}
    \node[font = \footnotesize] at (2,-4.53) {$\lambda = (2,2,2,2)$};

    \node[font = \footnotesize] at (2,-5.15) {$A<B,\quad f(A)<f(B)$};

  \end{scope}

  \begin{scope}[shift = {(15.6,0)}]
    \node[font = \small\bfseries] at (2,1.0) {Wrapping};

    \ribbonwrappingexample{1}{1}
    \node[font = \footnotesize] at (2,-4.53) {$\lambda = (2,2,2,2)$};

    \node[font = \footnotesize] at (2,-5.15) {$A<B,\quad f(A)\le f(B)$};

  \end{scope}
\end{tikzpicture}
\caption{Gray cells form $Y_\lambda$. The label $A:1$ means $f(A) = 1$. Independent tiles may share a step. If $A$ directly precedes $B$, equal numbers are allowed only when $B$ wraps $A$ (right).}
\end{figure}
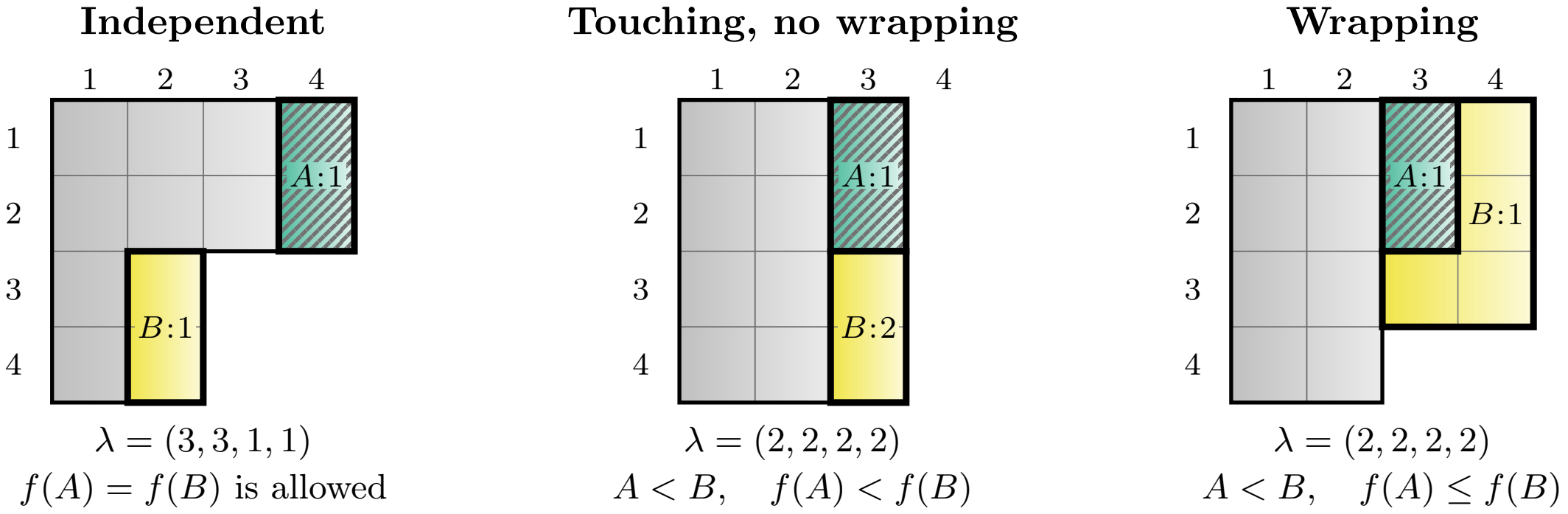

For tiles $A,B$, we impose $A<B$ whenever a cell of $A$ shares its lower or right edge with a cell of $B$, and take the transitive closure. This order records which tiles must be added first. We say that $A$ \defin{directly precedes} $B$ if $A<B$ and no tile is required to follow $A$ and precede $B$. A numbering respects this order if it is nondecreasing, with equal numbers on directly preceding tiles allowed only when the later tile wraps the earlier one (see Figure~\ref{fig:ordered_tiling_examples}).

Wrapping ribbons may share a step or occur in different steps. This flexibility enables the cancellation in Section~\ref{subsec:fixed_tiling_cancellation}. For simultaneous moves, all arcs are present at the start, and decreasing source order determines the ribbons.

An \defin{ordered tiling} is a tiling $T$ together with a numbering $f:T\longrightarrow\mathbb Z_{>0}$ respecting this order. Set $s_{T,f} := |\operatorname{im}f|$ and require $\operatorname{im}f = \{1,\ldots,s_{T,f}\}$. The number $f(A)$ records the step containing $A$. The \defin{sign} of $(T,f)$ is $(-1)^{s_{T,f}}$, with $s_{T,f} = 0$ for the empty tiling. We write $AB$ for one step containing both tiles and $A\mid B$ for two successive steps.

\setlength{\parskip}{3pt plus 2pt minus 1pt}
\begin{corollary}
\label{cor:ordered_tilings}
For every dominant weight $\lambda$,
\begin{equation}
\label{eq:ordered_ribbon_inverse}
\sch\: L(\lambda)
 = \sum_{\nu\in P_n}
\sum_{\substack{(T,f)\text{ ordered}\\T\text{ tiles }Y_{\nu/\lambda}}}
(-1)^{s_{T,f}}\sch\: \nabla(\nu).
\end{equation}
For each endpoint the inner sum is finite. The outer sum is interpreted coefficientwise as in Corollary~\ref{cor:path_expansion}.
\end{corollary}
\begin{proof}
By Corollary~\ref{cor:path_expansion}, it suffices to identify paths with ordered tilings, with path length equal to the number of labels. Take an ordered tiling $(T,f)$ of $Y_{\nu/\lambda}$. We must check that all bead moves corresponding to one label are admissible before that step begins.

Every linear extension of the tile order on $T$ is an addition order, since all required upper and left neighbors are then present. If two tiles $A$ and $B$ are incomparable, they lie strictly northeast or southwest of one another, so the intervals on the integer line below their arcs are disjoint. The corresponding bead moves can therefore be performed in either order.

Suppose that two tiles $A$ and $B$ are not independent, with $A<B$ in the tile order. First assume that $A$ directly precedes $B$. Add all other predecessors of $B$ first and then $A,B$ consecutively, so $A\cup B$ is a skew diagram. In this case $B$ wraps $A$ exactly when the interval on the integer line below the arc of $A$ lies strictly inside the one below the arc of $B$. The cells just right of $h(A)$ and below $t(A)$ lie on the northwest to southeast diagonals immediately outside $A$. After adding $A$, these are the first vacant cells on those diagonals, read southeastwards: the row of $t(A)$ previously ended just before it, and the next row ends no farther right.

If the interval below the arc of $B$ strictly contains the one below the arc of $A$, then $B$ must fill both vacancies, since a Young diagram has no gaps along these diagonals. Filling both cells also forces strict containment. If $t(A)$ is in the last row, the lower diagonal has no vacancy, so strict containment is impossible.

Let $A<B$ have the same label. Every tile $C$ between them has that label, since $f(A)\le f(C)\le f(B)$. Choose a chain of direct precedences from $A$ to $B$. In each consecutive pair the later tile wraps the earlier one, by the numbering rule. The corresponding arc intervals are strictly nested by the preceding argument, so the interval below the arc of $A$ lies strictly inside the one below the arc of $B$.

Now, remove the tiles of $T$ in decreasing label order, and in decreasing source order within each label. The disjointness for incomparable tiles and strict containment for comparable tiles with equal labels make the chosen order a reverse addition order. Every removal is admissible when made, and earlier moves of its label have changed nothing inside its interval. Thus all moves of that label were admissible at the start of the step. Each label therefore gives one step, and we obtain a path from $\nu$ to $\lambda$ of length $s_{T,f}$.

Conversely, take a path from $\nu$ to $\lambda$. Arcs from distinct sources in one step have disjoint or strictly nested intervals, and distinct targets~\cite[Lemma~6.2.2(1)]{Banff}. In each step, we perform the bead moves in decreasing source order. Each earlier move changes only endpoints outside every later interval, so all moves remain admissible and remove ribbons by Lemma~\ref{lem:bead_ribbon_independent}. Read the removals backwards as additions, and number the groups in that order, starting with~$1$.

If $A$ directly precedes $B$ and they have the same label, they share an edge, so their intervals meet. Since $B$ was removed first, its interval strictly contains that of $A$, and therefore $B$ wraps $A$. Hence the numbering is allowed, and we obtain an ordered tiling $(T,f)$ of $Y_{\nu/\lambda}$. The two constructions are inverses. Each label corresponds to one step, so the path length is $s_{T,f}$ and the signs agree.
\end{proof}

\section{Ribbon cancellation and tail growth}
\label{sec:cancellation}

\subsection{Removing wrapped ordered tilings}
\label{subsec:fixed_tiling_cancellation}
We show that all ordered tilings containing a wrapping pair cancel in the alternating sum.

\begin{figure}[!htb]
\label{fig:wrapping_involution}
\centering
\begin{tikzpicture}[x = 0.70cm,y = 0.70cm]
  \node[font = \small\bfseries] at (2,0.88) {One step};

  \ribbonwrappingexample{1}{1}
  \node[font = \small] at (2,-4.53) {$A\ B$};

  \node[font = \small] at (2,-5.15) {$s_{T,f} = 1,\qquad\text{sign} = -1$};

  \draw[<->,line width = 0.9pt] (4.8,-1.8)--(9.4,-1.8);

  \node[font = \small,align = center] at (7.1,-1) {split/merge\\a step};

  \begin{scope}[shift = {(10.5,0)}]
    \node[font = \small\bfseries] at (2,0.88) {Two steps};

    \ribbonwrappingexample{1}{2}
    \node[font = \small] at (2,-4.53) {$A\mid B$};

    \node[font = \small] at (2,-5.15) {$s_{T,f'} = 2,\qquad\text{sign} = +1$};

  \end{scope}
\end{tikzpicture}
\caption{The direct involution on the wrapping pair from Figure~\ref{fig:ordered_tiling_examples}. Splitting off $A$ or joining it to the following step preserves the ribbons and changes $s_{T,f}$ by one.}
\end{figure}
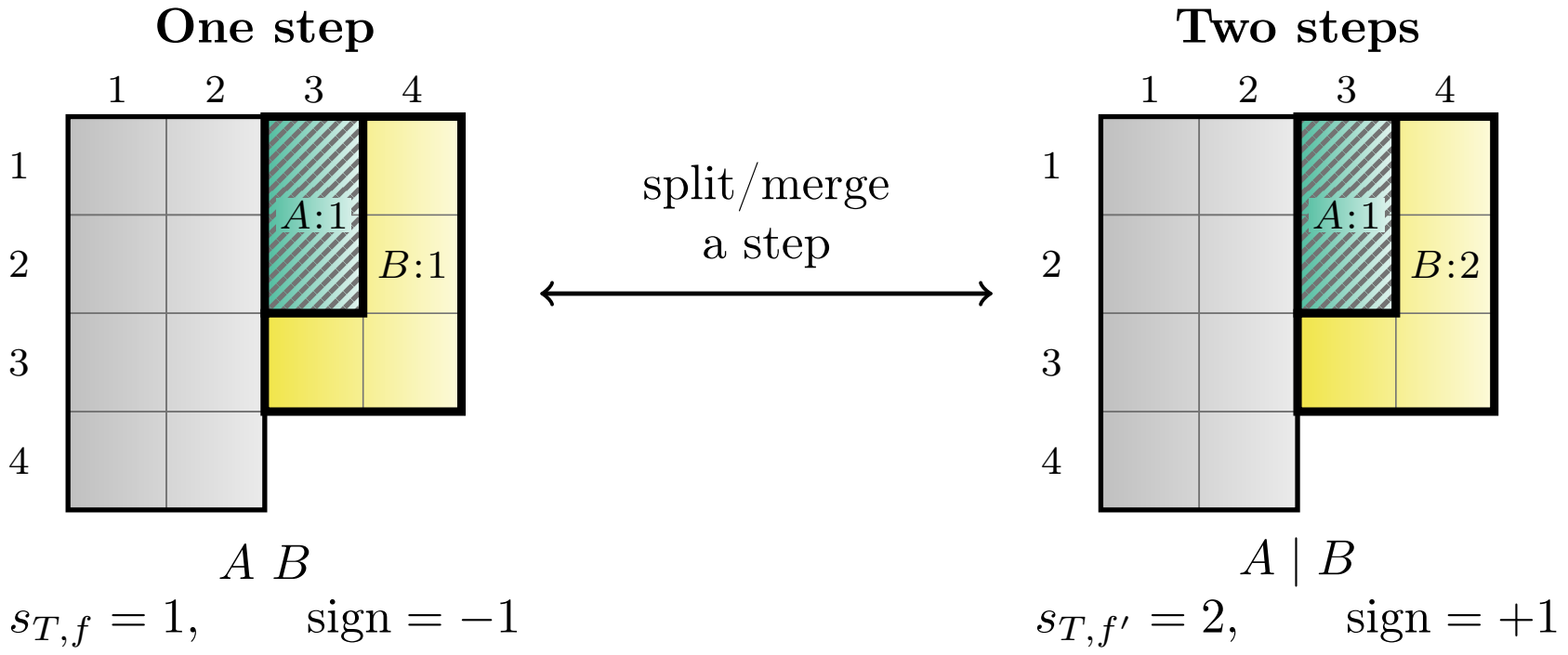

\begin{lemma}
\label{lem:wrapped_ordered_cancellation}
The signed sum over all ordered tilings $(T,f)$ with a fixed ribbon set $T$ containing a wrapping pair is zero. In particular,
\begin{equation}
\label{eq:ordered_nonwrapping_inverse}
\sch\: L(\lambda)
 = \sum_{\nu\in P_n}
\sum_{\substack{(T,f)\text{ ordered}\\T\text{ nonwrapping}\\T\text{ tiles }Y_{\nu/\lambda}}}
(-1)^{s_{T,f}}\sch\: \nabla(\nu).
\end{equation}
\end{lemma}
\begin{proof}
We define an involution on ordered tilings with a wrapping pair, preserving $T$ and pairing numberings whose values of $s_{T,f}$ differ by one. Fix a wrapped ribbon $A$ that wraps no tile itself. Such a ribbon exists: a wrapper's head lies strictly farther right than the wrapped ribbon's head, so wrapping cannot cycle. Let $B$ wrap $A$. Their boundary shows that $B$ is the only tile directly preceded by $A$. Every tile required before $A$ therefore occurs in a strictly earlier step, and every tile required after $A$ occurs at or after $B$.

If $A$ shares a step with other tiles, put $A$ alone in a new step immediately before it. If $A$ is alone, join it to the following step, which exists since $B$ occurs later. Both operations respect the preceding order conditions and are inverse after renumbering the steps. They change $s_{T,f}$ by one and hence reverse the sign. Figure~\ref{fig:wrapping_involution} shows the two ribbon case.
\end{proof}

\subsection{Forgetting the numbering}
We show that the signed sum over all numberings of a nonwrapping tiling $T$ is $(-1)^{|T|}$.

\begin{proposition}
\label{prop:ribbon_formula}
For each fixed nonwrapping tiling $T$, the signed sum over all its allowed numberings is $(-1)^{|T|}$, where $|T|$ is the number of ribbons. In particular, for every dominant weight $\lambda$,
\begin{equation}
\label{eq:signed_ribbon_inverse}
\sch\: L(\lambda)
 = \sum_{\nu\in P_n}
\sum_{\substack{T\text{ nonwrapping}\\T\text{ tiles }Y_{\nu/\lambda}}}
(-1)^{|T|}\sch\: \nabla(\nu).
\end{equation}
\end{proposition}
\begin{proof}
Induct on $|T|$, with the empty tiling contributing $1$. Let $k$ be the number of ribbons that can be added first. Since $T$ is nonwrapping, the possible first steps are exactly the nonempty subsets of these independent ribbons. If the first step contains $j$ ribbons, the remaining tiling contributes $(-1)^{|T|-j}$ by induction, and the first step supplies another minus sign. Summing over the choices gives
\[
(-1)^{|T|}\sum_{j = 1}^{k}\binom{k}{j}(-1)^{j-1} = (-1)^{|T|}.
\]
The last equality follows since $0 = (1-1)^k = 1+\sum_{j = 1}^{k}\binom{k}{j}(-1)^j$. Figure~\ref{fig:nonwrapping_cancellation} illustrates the case $k = |T| = 2$.
\end{proof}

\begingroup
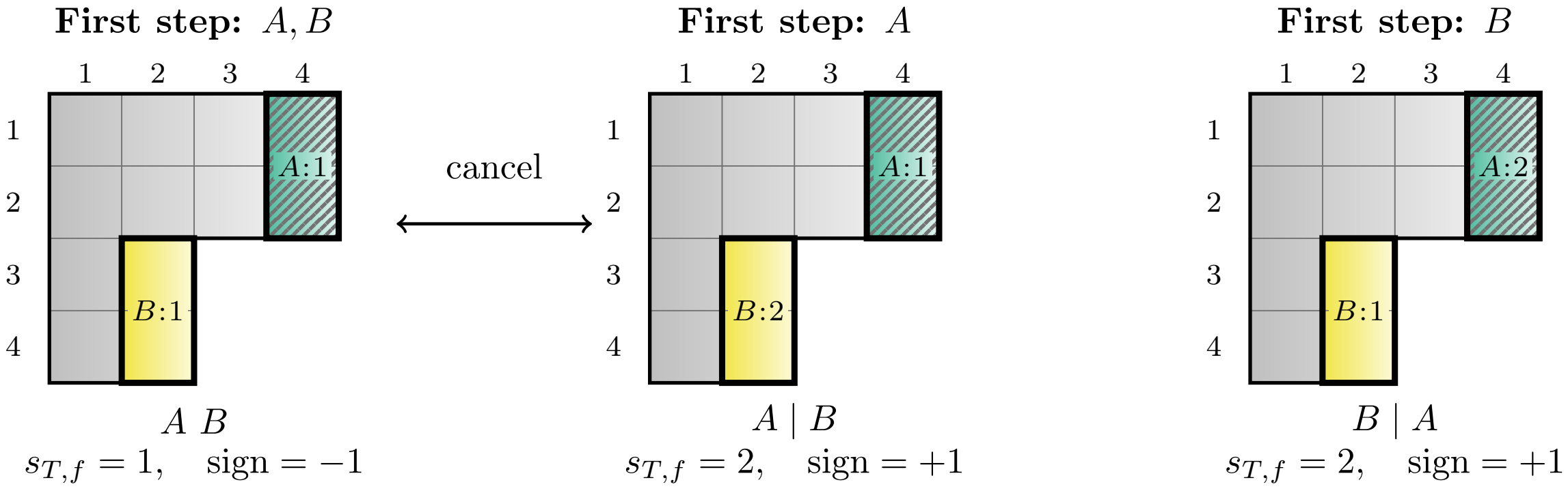
\begin{figure}[!htb]
\label{fig:nonwrapping_cancellation}
\centering
\begin{tikzpicture}[
  x = 0.70cm,y = 0.70cm,
  ribbon outline/.append style = {line width = 0.06cm},
  ribbon number/.append style = {inner sep = 1pt}
]
  \node[font = \small\bfseries] at (2,0.97) {First step: $A,B$};

  \ribbonindependentexample{1}{1}
  \node[font = \small] at (2,-4.53) {$A\ B$};

  \node[font = \small] at (2,-5.15) {$s_{T,f} = 1,\quad\text{sign} = -1$};

  \draw[<->,line width = 0.9pt] (4.8,-1.8)--(7.5,-1.8);

  \node[font = \small,align = center] at (6.15,-1) {cancel};

  \begin{scope}[shift = {(8.3,0)}]
    \node[font = \small\bfseries] at (2,0.97) {First step: $A$};

    \ribbonindependentexample{1}{2}
    \node[font = \small] at (2,-4.53) {$A\mid B$};

    \node[font = \small] at (2,-5.15) {$s_{T,f} = 2,\quad\text{sign} = +1$};

  \end{scope}

  \begin{scope}[shift = {(16.6,0)}]
    \node[font = \small\bfseries] at (2,0.97) {First step: $B$};

    \ribbonindependentexample{2}{1}
    \node[font = \small] at (2,-4.53) {$B\mid A$};

    \node[font = \small] at (2,-5.15) {$s_{T,f} = 2,\quad\text{sign} = +1$};

  \end{scope}
\end{tikzpicture}
\caption{The three numberings of the independent ribbons in Figure~\ref{fig:ordered_tiling_examples}, grouped by their first step. The first two contributions cancel, leaving $1 = (-1)^{|T|}$.}
\end{figure}
\endgroup

\subsection{Nonnegative gap vector}
We introduce a \defin{gap vector} that will be used to prove that the ribbon recursion terminates.

Let $\mathbb N = \{0,1,\ldots\}$. For $\lambda\in P_n$ put
\[
\mathsf{d}(\lambda) = (\lambda_1-\lambda_2,\ldots,\lambda_1-\lambda_n)
\in\mathbb N^{n-1}.
\]
We compare these vectors in lexicographic order, denoted by $<_{\lex}$.
Recall that the \defin{maximal tail} consists of the initial rows of equal length.

\begin{lemma}
\label{lem:gap_descent}
If adding a $\blacktriangle$-ribbon to $Y_\lambda$ gives $Y_\mu$ and the ribbon uses a row below the maximal tail of $\lambda$, then
$\mathsf{d}(\mu)<_{\lex}\mathsf{d}(\lambda)$.
There are only finitely many sequences of $\blacktriangle$-ribbon additions from a fixed diagram in which every added ribbon uses a row below the current maximal tail.
\end{lemma}
\begin{proof}
If the ribbon misses the first row, the first affected gap decreases. Otherwise, the diagonal condition allows just one new cell in the first row, and connectedness extends the maximal tail. Thus the first positive gap becomes zero, while earlier gaps remain zero. In either case, $\mathsf{d}$ decreases lexicographically.

Each ribbon has at most $2(n-1)$ cells, by Lemma~\ref{lem:bead_ribbon_independent}, so each gap increases by at most $2(n-1)$ in one addition. The first gap never increases, so the number of its decreases is bounded by its initial value. A later gap can increase only when an earlier gap decreases. Inductively, it therefore has a bounded number of increases, each of bounded size. This bounds the gap above. Since it is a nonnegative integer, it can also decrease only a bounded number of times. Thus only finitely many gap vectors can occur. Since the vector strictly decreases at each step and there are finitely many possible next ribbons, there are only finitely many such sequences.
\end{proof}

Figure~\ref{fig:tail_diagonal_condition} shows why a $\blacktriangle$-ribbon added entirely within the maximal tail must be a domino.

\begingroup
\begin{figure}[!htb]
\label{fig:tail_diagonal_condition}
\centering
\begingroup
\newcommand{\taildiagcell}[2]{%
  \draw[black!55,line width = 0.3pt] (#1-1,-#2) rectangle (#1,1-#2);%

}
\begin{tikzpicture}[x = 0.80cm,y = 0.80cm]
  \foreach \offset in {0,9} {
    \begin{scope}[shift = {(\offset,0)}]
      \shadebase{0}{1/3,2/3,3/2,4/2}
      \foreach \row/\endpoint in {1/3,2/3,3/2,4/2} {
        \foreach \col in {1,...,\endpoint} {
          \taildiagcell{\col}{\row}
        }
      }
      \draw[black,line width = 1pt]
        (0,0)--(3,0)--(3,-2)--(2,-2)--(2,-4)--(0,-4)--cycle;

      \foreach \row in {1,...,4} {
        \node[font = \scriptsize,anchor = east] at (-0.15,0.5-\row) {\row};

      }
      \draw[black,line width = 0.8pt]
        (-0.6,0)--(-0.85,0)--(-0.85,-2)--(-0.6,-2);

      \node[font = \scriptsize,align = center] at (-1.85,-1) {maximal\\tail};

    \end{scope}
  }

  \node[font = \small\bfseries] at (2,0.97) {One cell in row $1$};

  \shadetile{green}{(3,0) rectangle (4,-2)}
  \foreach \row in {1,2} {\taildiagcell{4}{\row}}
  \path[ribbon hatch] (3,0) rectangle (4,-2);

  \draw[ribbon outline, line width = 0.06cm] (3,0) rectangle (4,-2);

  \draw[black,dashed, line width = 0.45mm] (0,-4)--(4,0);

  \foreach \col in {1,...,4} {
    \node[font = \scriptsize] at (\col-0.5,0.3) {\col};

  }
  \node[ribbon label,font = \scriptsize,on tile = green] at (3.5,-0.5) {$h(s)$};

  \node[ribbon label,font = \scriptsize,on tile = green] at (3.5,-1.5) {$t(s)$};

  \node[font = \small] at (2,-4.53) {A domino in the tail};

  \begin{scope}[shift = {(9,0)}]
    \node[font = \small\bfseries] at (2.5,0.97) {Two cells in row $1$};

    \shadetile{yellow}{(3,0)--(5,0)--(5,-1)--(4,-1)--(4,-3)--(3,-3)--(3,-4)--(2,-4)--(2,-2)--(3,-2)--cycle}
    \foreach \row/\col in {1/4,1/5,2/4,3/3,3/4,4/3} {
      \taildiagcell{\col}{\row}
    }
    \draw[ribbon outline, line width = 0.06cm]
      (3,0)--(5,0)--(5,-1)--(4,-1)--(4,-3)--(3,-3)--(3,-4)--(2,-4)--(2,-2)--(3,-2)--cycle;

    \draw[black,dashed, line width = 0.45mm] (1,-4)--(5,0);

    \foreach \col in {1,...,5} {
      \node[font = \scriptsize] at (\col-0.5,0.3) {\col};

    }
    \node[ribbon label,font = \scriptsize,on tile = yellow] at (4.5,-0.5) {$h(s)$};

    \node[ribbon label,font = \scriptsize,on tile = yellow] at (3.5,-0.5) {$u$};

    \node[ribbon label,font = \scriptsize,on tile = yellow] at (2.5,-3.5) {$t(s)$};

    \node[font = \small] at (2.5,-4.53) {$d(u)<d(h(s))$: excluded};

  \end{scope}
\end{tikzpicture}
\endgroup
\caption{A $\blacktriangle$-ribbon added entirely within the maximal tail must be a domino.}
\end{figure}
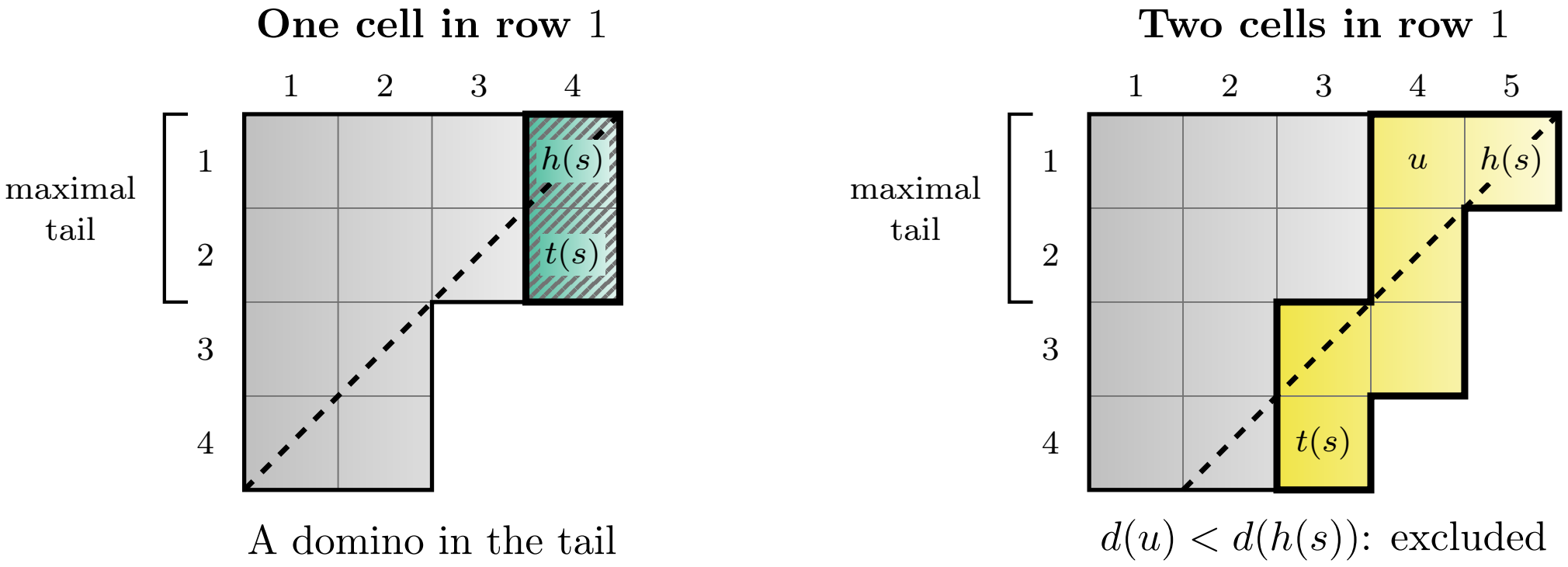
\endgroup

\begin{corollary}
\label{cor:non_domino_descent}
Adding a nondomino $\blacktriangle$-ribbon strictly decreases $\mathsf{d}$ lexicographically.
\end{corollary}
\begin{proof}
If the ribbon is contained entirely in the maximal tail, dominance forces it to start in the first row. By the diagonal condition, the ribbon has only one cell in the first row
(see Figure~\ref{fig:tail_diagonal_condition}).  Since the tail rows have equal length, it is a vertical strip. Its height is one more than its width, so it is a domino. Hence, a nondomino ribbon uses a row below the tail, and Lemma~\ref{lem:gap_descent} applies.
\end{proof}

We now show that, in a nonwrapping tiling, adding a domino at the top of the current tail forces all later additions in those two rows to be dominoes. This will limit the possible tilings. We call a vertical domino in rows $1,2$ an \defin{upper domino}.

\begin{lemma}
\label{lem:frozen_upper_pair}
In an addition order for a nonwrapping tiling, after a domino is added at the top of the current tail, every subsequent nondomino ribbon lies strictly below it.
\end{lemma}
\begin{proof}
Suppose a domino has been added at the top of the current tail, and a
later nondomino ribbon occupies one of its two rows. Let $R$ be the first
such ribbon and $D$ the last domino added in those rows before $R$.
We will show that $R$ wraps $D$ or another earlier tile, contradicting
the assumption that the tiling is nonwrapping.
Since $R$ has height at least three and width at least two, its boundary
wraps $D$ if the cell just below $D$ is empty. Otherwise, that cell belongs
to a tile added strictly between $D$ and $R$, below those two rows.

We may therefore assume that the cell just below $D$ is occupied.
No tile added strictly between $D$ and $R$ meets the first two rows.
These rows still have equal length, so $R$ starts just to the right of
$D$ in row~$1$. Put $q=d(t(D))=d(h(R))$, so $d(t(R))=q+1$.
Mark $D$, and then, in addition order, mark each intervening tile sharing
an edge with a marked tile. The marked tiles occupy consecutive rows
starting with row~$1$.
Every marked cell below row~$2$ has residue at least $q+1$.
Indeed, the head of a newly marked tile lies either to the right of a
marked cell in its row, or immediately below a marked cell in the last
marked row. That earlier cell is $t(D)$ or lies below row~$2$, so induction
and the diagonal condition show that every cell of the newly marked tile
has residue at least $q+1$.

Consequently, $t(R)$ lies below all marked rows. Otherwise, it would lie
strictly to the right of a marked cell of residue at least $q+1$,
contrary to $d(t(R))=q+1$.
Let $A$ be the last marked tile. No later tile before $R$ shares an edge
with $A$, so we may move $A$ immediately before $R$ in the addition order.
Thus $A\cup R$ is a skew diagram.

The cell right of $h(A)$ and the cell below $t(A)$ remain vacant until
$R$ is added. Filling either would mark a later tile.
Since $R$ crosses every marked row, it contains the first cell.
If $t(A)$ is in column $c$, then in the row below it $R$ starts at or
to the left of $c$, while overlap with the preceding row forces it to
reach past $c$. Thus $R$ also contains the second cell and wraps $A$,
a contradiction.
\end{proof}

\begin{example}
The diagrams illustrate the two cases in the proof. On the left, start from $(1,1,1)$ and add $D$, then $R$. In the other two diagrams, start from $(3,3,3,2,2,0)$ and add $D$, $S$, then $R$.
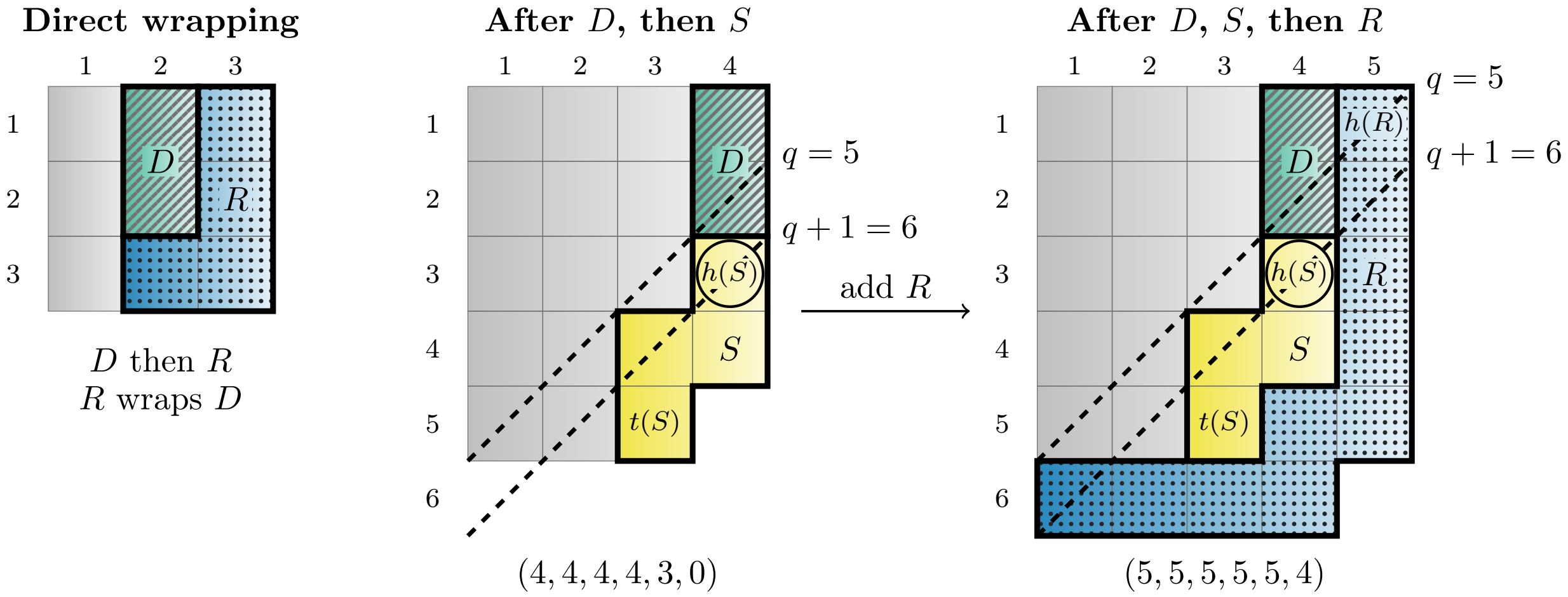
\begin{center}
\begingroup
\newcommand{\dominocasecell}[2]{%
  \draw[black!55,line width = 0.25pt] (#2-1,-#1) rectangle (#2,1-#1);%

}
\newcommand{\dominocasebase}{%
  \shadebase{0}{1/3,2/3,3/3,4/2,5/2}
  \foreach \row/\endpoint in {1/3,2/3,3/3,4/2,5/2} {
    \foreach \col in {1,...,\endpoint} {
      \dominocasecell{\row}{\col}
    }
  }
  \foreach \row in {1,...,6} {
    \node[font = \scriptsize,anchor = east] at (-0.2,0.5-\row) {\row};

  }
}
\newcommand{\dominocaseprefix}[1]{%
  \shadetile{green}{(3,0) rectangle (4,-2)}
  \foreach \row in {1,2} {\dominocasecell{\row}{4}}
    \begin{scope}
    \clip (3,0) rectangle (4,-2);

    \foreach \k in {-7,...,14} {
      \draw[black!55, line width = 1pt, yshift = {3pt*\k}]
        (3,-2) -- (4,-1);

    }
  \end{scope}

  \draw[ribbon outline, line width = 0.06cm] (3,0) rectangle (4,-2);

  \shadetile{yellow}{(3,-2)--(4,-2)--(4,-4)--(3,-4)--(3,-5)--(2,-5)--(2,-3)--(3,-3)--cycle}
  \foreach \row/\col in {3/4,4/3,4/4,5/3} {
    \dominocasecell{\row}{\col}
  }
  \draw[ribbon outline, line width = 0.06cm]
    (3,-2)--(4,-2)--(4,-4)--(3,-4)--(3,-5)--(2,-5)--(2,-3)--(3,-3)--cycle;

  \foreach \residue/\expr in {5/{q = 5}, 6/{q+1 = 6}} {
    \draw[line width = 0.45mm, black,
          dashed]
      (0,-\residue) -- (#1, {#1-\residue})
      node[right, xshift = 0.55mm, yshift = 0.65mm,
           inner sep = 2pt, font = \small] {$\expr$};

  }

  \node[ribbon label,on tile = green] at (3.5,-1) {$D$};

  \node[ribbon label,on tile = yellow] at (3.5,-3.5) {$S$};

  \node[ribbon label,font = \scriptsize,inner sep = 0.5pt,on tile = yellow] at (3.5,-2.5) {$h(S)$};

  \draw[black,line width = 0.8pt] (3.5,-2.5) circle (0.44);

  \node[ribbon label,font = \scriptsize,inner sep = 0.5pt,on tile = yellow] at (2.5,-4.5) {$t(S)$};

}
\begin{tikzpicture}[x = 0.78cm,y = 0.78cm]

% \draw[thin,yellow] (0,0) grid (4,4);

  \node[font = \small\bfseries] at (1.5,0.85) {Direct wrapping};

  \path[base shade] (0,0) rectangle (1,-3);

  \foreach \row in {1,2,3} {
    \dominocasecell{\row}{1}
    \node[font = \scriptsize,anchor = east] at (-0.2,0.5-\row) {\row};

  }
  \foreach \col in {1,2,3} {
    \node[font = \scriptsize] at (\col-0.5,0.28) {\col};

  }
  \shadetile{green}{(1,0) rectangle (2,-2)}
  \foreach \row in {1,2} {\dominocasecell{\row}{2}}
  \path[ribbon hatch] (1,0) rectangle (2,-2);

  \draw[ribbon outline, line width = 0.06cm] (1,0) rectangle (2,-2);

  \shadetile{blue}{(2,0)--(3,0)--(3,-3)--(1,-3)--(1,-2)--(2,-2)--cycle}
  \foreach \row/\col in {1/3,2/3,3/2,3/3} {
    \dominocasecell{\row}{\col}
    \path[pattern = {Dots[distance = 3pt, radius = 0.65pt]},
      pattern color = black!85]
      (\col-1,-\row) rectangle (\col,1-\row);

  }
  \draw[ribbon outline, line width = 0.06cm] (2,0)--(3,0)--(3,-3)--(1,-3)--(1,-2)--(2,-2)--cycle;

  \node[ribbon label,on tile = green] at (1.5,-1) {$D$};

  \node[ribbon label,on tile = blue] at (2.5,-1.5) {$R$};

  \node[font = \small] at (1.5,-3.65) {$D\text{ then }R$};

  \node[font = \small] at (1.5,-4.2) {$R\text{ wraps }D$};

  \begin{scope}[shift = {(5.6,0)}]
    \node[font = \small\bfseries] at (2,0.85) {After $D$, then $S$};

    \dominocasebase
    \dominocaseprefix{4}
    \foreach \col in {1,...,4} {
      \node[font = \scriptsize] at (\col-0.5,0.28) {\col};

    }
    \node[font = \small] at (2,-6.52) {$(4,4,4,4,3,0)$};

  \end{scope}
  \draw[->,line width = 0.7pt] (10.05,-3)--(12.3,-3)
    node[midway,above,font = \small] {add $R$};

  \begin{scope}[shift = {(13.2,0)}]

    \node[font = \small\bfseries] at (2.5,0.85) {After $D$, $S$, then $R$};

    \dominocasebase
    \shadetile{blue}{(4,0)--(5,0)--(5,-5)--(4,-5)--(4,-6)--(0,-6)--(0,-5)--(3,-5)--(3,-4)--(4,-4)--cycle}
    \foreach \row/\col in {1/5,2/5,3/5,4/5,5/4,5/5,6/1,6/2,6/3,6/4} {
      \dominocasecell{\row}{\col}
      \path[pattern = {Dots[distance = 3pt, radius = 0.65pt]},
      pattern color = black!85]
        (\col-1,-\row) rectangle (\col,1-\row);

    }
    \draw[ribbon outline, line width = 0.06cm]
      (4,0)--(5,0)--(5,-5)--(4,-5)--(4,-6)--(0,-6)--(0,-5)--(3,-5)--(3,-4)--(4,-4)--cycle;

   \dominocaseprefix{5}
    \foreach \col in {1,...,5} {
      \node[font = \scriptsize] at (\col-0.5,0.28) {\col};

    }
    \node[ribbon label,font = \scriptsize,inner sep = 0.5pt,on tile = blue] at (4.5,-0.5) {$h(R)$};

    \node[ribbon label,on tile = blue] at (4.5,-2.5) {$R$};

    \node[font = \small] at (2.5,-6.52) {$(5,5,5,5,5,4)$};

  \end{scope}
\end{tikzpicture}
\endgroup
\end{center}
On the left, $R$ wraps $D$. In the middle, the circled cell below $D$ already belongs to $S$. Adding $R$ on the right wraps $S$, but not $D$. Thus, both attempted additions produce wrapping tilings.
\end{example}

\section{The character formula}
\label{section_proof_char_formula_pn}

\subsection{Euler characters and thin Kac modules}
We show that $\mathcal E(\lambda)$ is the signed sum of thin Kac supercharacters obtained by domino tilings at the tail of $\lambda$.

Let $\tau(\sigma)$ denote the length of the maximal tail of $\sigma\in P_n$, and set
\[
\beta_i = -\varepsilon_{2i-1}-\varepsilon_{2i}
\quad(1\le i\le\lfloor n/2\rfloor).
\]

\begin{lemma}
\label{lem:euler_kac_series}
For $\lambda\in P_n$ and $r = \lfloor\tau(\lambda)/2\rfloor$,
\begin{equation}
\label{eq:euler_kac_series}
\mathcal E(\lambda)
 =
\sum_{n_1 \ge \ldots \ge n_r \ge 0}
(-1)^{n_1 + \ldots + n_r}
\sch\: \nabla\!\left(\lambda-\sum_{i = 1}^{r}n_i\beta_i\right).
\end{equation}
Here $n_i$ counts dominoes in rows $2i-1,2i$ of the fixed tail, and each domino contributes a minus sign. The inequalities express dominance. The series is interpreted coefficientwise, as in Corollary~\ref{cor:path_expansion}.
\end{lemma}
\begin{proof}
Put $k = \tau(\lambda)$ and factor the antisymmetrizer in~\eqref{eqn_Euler_char} through $S_k$. The factors outside the tail are $S_k$-invariant, so the thin denominator identity~\cite[Theorem~3.2]{HIR21} gives
\[
\mathcal E(\lambda) = (-1)^{p(\lambda)}e^{-\rho}R^{-1}\mathcal F_W\left(\frac{e^{\lambda+\rho}}{\prod_{j = 1}^{r}(1-e^{-\beta_1 - \ldots - \beta_j})}\right).
\]
Expanding the denominator, the $j$-th factor has exponent multiplicity $n_j-n_{j+1}$, with $n_{r+1} = 0$, so each weakly decreasing tuple occurs once. Formula~\eqref{eqn_thin_Kac_sch} and
$p(\lambda-\sum_i n_i\beta_i)\equiv p(\lambda)+\sum_i n_i \! \pmod 2$
give~\eqref{eq:euler_kac_series}.
\end{proof}

\subsection{Ribbon recursion}
\label{subsec:finite_diagram_labels}
\begin{definition}
\label{def:free_domino_column}
Let $T$ tile $Y_{\nu/\lambda}$. If the rightmost column of the maximal tail of $\nu$ consists entirely of vertical dominoes of $T$, call it a \defin{removable domino column}. A tiling is \defin{reduced} if it is nonwrapping and has no removable domino column.
\end{definition}
\begin{lemma}
\label{lem:unique_domino_completion}
Every nonwrapping tiling is obtained uniquely from a reduced tiling $T_0$, with endpoint $\mu$, by adding $m_i$ dominoes in each fixed row pair $2i-1,2i$, where
\[
r = \lfloor\tau(\mu)/2\rfloor,
\qquad m_1 \ge \ldots \ge m_r \ge 0.
\]
Its endpoint is $\mu-\sum_i m_i\beta_i$ and its sign is $(-1)^{|T_0|+\sum_i m_i}$. The inverse operation repeatedly deletes the removable domino column.
\end{lemma}
\begin{proof}
Deleting a removable domino column preserves dominance. The remaining ribbons, added in their original relative order, again form a nonwrapping tiling.
Deletion is deterministic and terminates. The maximal tail can only grow as its equal rows are lowered, so the deleted columns have even heights, nondecreasing from right to left. Thus the numbers $m_i$ of deleted dominoes in the fixed row pairs satisfy $m_1 \ge \ldots \ge m_r$ and are determined by the two endpoints.

Conversely, add the prescribed columns from left to right, with dominoes added from top to bottom within each column. Dominance is preserved, and no wrapping is created: old ribbons lie in columns at most $\mu_1$, and a vertical domino cannot wrap a $\blacktriangle$-ribbon. Deleting the rightmost completed columns reverses these additions and stops at $T_0$.
\end{proof}

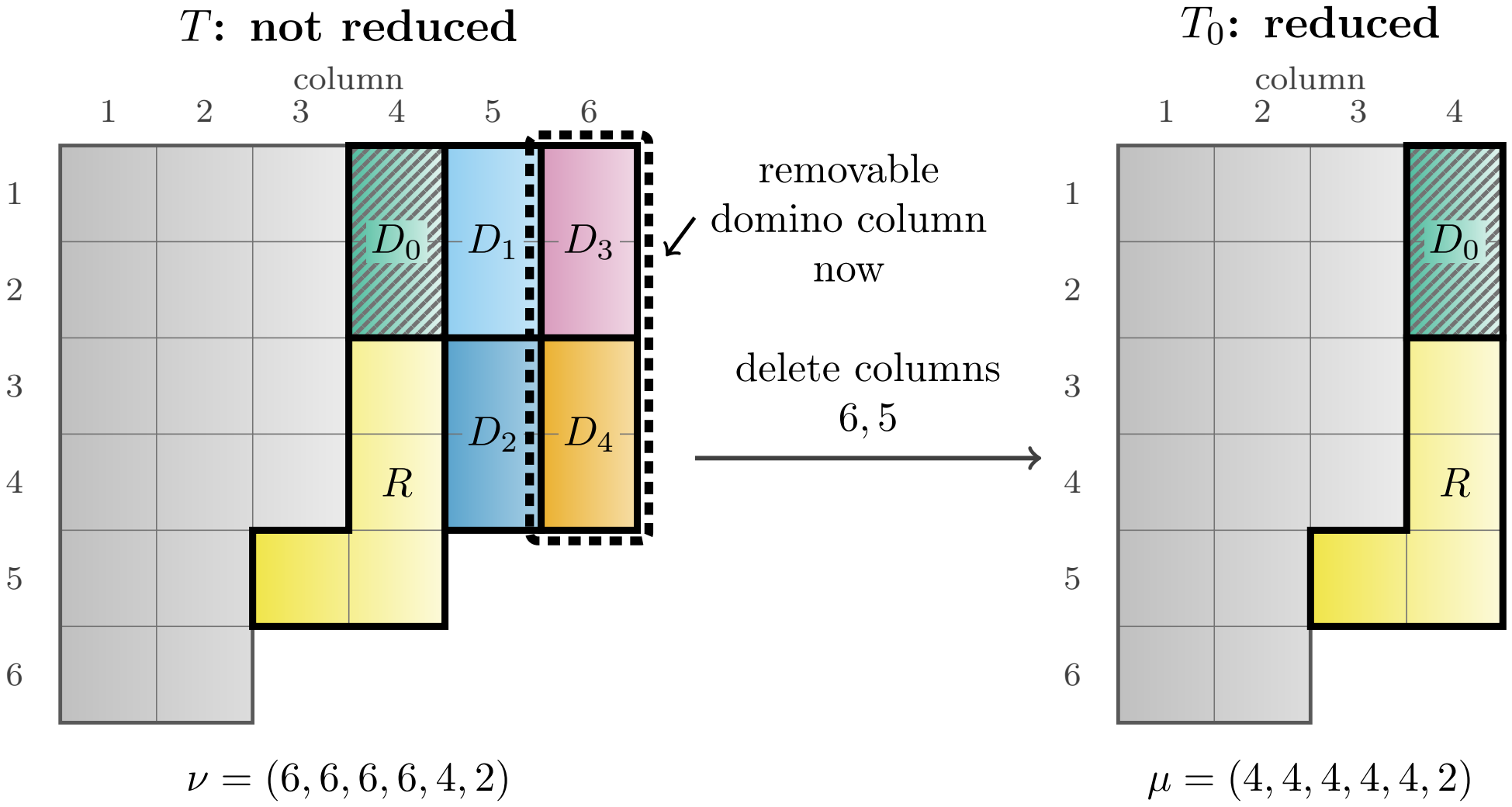
\begin{figure}[!htb]
\label{fig:free_columns}
\centering
\begingroup
\newcommand{\freeexamplecell}[2]{%
  \draw[black!55,line width = 0.25pt] (#1-1,-#2) rectangle (#1,1-#2);%

}
\begin{tikzpicture}[x = 0.82cm,y = 0.82cm] 
  \foreach \offset in {0,11} {
    \begin{scope}[shift = {(\offset,0)}]
      \shadebase{0}{1/3,2/3,3/3,4/3,5/2,6/2}
      \foreach \row/\endpoint in {1/3,2/3,3/3,4/3,5/2,6/2} {
        \foreach \col in {1,...,\endpoint} {\freeexamplecell{\col}{\row}}
      }
      \shadetile{green}{(3,0) rectangle (4,-2)}
      \foreach \row in {1,2} {\freeexamplecell{4}{\row}}
      \shadetile{yellow}{(3,-2)--(4,-2)--(4,-5)--(2,-5)--(2,-4)--(3,-4)--cycle}
      \foreach \row in {3,4,5} {\freeexamplecell{4}{\row}}
      \freeexamplecell{3}{5}
      \draw[black!65,line width = 0.9pt]
        (0,0)--(3,0)--(3,-4)--(2,-4)--(2,-6)--(0,-6)--cycle;

      \path[ribbon hatch] (3,0) rectangle (4,-2);

      \draw[ribbon outline, line width = 0.06cm] (3,0) rectangle (4,-2);

      \draw[ribbon outline, line width = 0.06cm]
        (3,-2)--(4,-2)--(4,-5)--(2,-5)--(2,-4)--(3,-4)--cycle;

      \node[ribbon label,on tile = green] at (3.5,-1) {$D_0$};

      \node[ribbon label,on tile = yellow] at (3.5,-3.5) {$R$};

      \foreach \row in {1,...,6} {
        \node[font = \scriptsize,anchor = east,text = black!75] at (-0.22,0.5-\row) {\row};

      }
    \end{scope}
  }
  \tikzset{
    tile sky/.style = {left color = ribbonsky!65, right color = ribbonsky!35},
    tile azure/.style = {left color = ribbonblue!65, right color = ribbonblue!35},
    tile orange/.style = {left color = ribbonorange!82, right color = ribbonorange!35}
  }
  %  Two completion columns, each with an upper and a lower domino.
  \foreach \col/\tilecolor/\tileid in {5/sky/1,6/purple/3} {
    \shadetile{\tilecolor}{(\col-1,0) rectangle (\col,-2)}
    \foreach \row in {1,2} {\freeexamplecell{\col}{\row}}
    \draw[ribbon outline, line width = 0.06cm] (\col-1,0) rectangle (\col,-2);

    \node[ribbon label,on tile = \tilecolor] at (\col-0.5,-1) {$D_{\tileid}$};

  }
  \foreach \col/\tilecolor/\tileid in {5/azure/2,6/orange/4} {
    \shadetile{\tilecolor}{(\col-1,-2) rectangle (\col,-4)}
    \foreach \row in {3,4} {\freeexamplecell{\col}{\row}}
    \draw[ribbon outline, line width = 0.06cm] (\col-1,-2) rectangle (\col,-4);

    \node[ribbon label,on tile = \tilecolor] at (\col-0.5,-3) {$D_{\tileid}$};

  }
  \foreach \col in {1,...,6} {
    \node[font = \scriptsize,text = black!75] at (\col-0.5,0.36) {\col};

  }
  \foreach \col in {1,...,4} {
    \node[font = \scriptsize,text = black!75] at (\col+10.5,0.36) {\col};

  }
  \node[font = \scriptsize,text = black!75] at (3,0.70) {column};

  \node[font = \scriptsize,text = black!75] at (13,0.70) {column};

  \node[font = \normalsize\bfseries] at (3,1.25) {$T$: not reduced};

  \node[font = \normalsize\bfseries] at (13,1.25) {$T_0$: reduced};

  \draw[black, dash pattern = on 3pt off 2pt,line width = 0.075cm,rounded corners = 2pt]
    (4.88,0.11) rectangle (6.12,-4.11);

  \node[font = \small,text = black,align = center] (removablenow) at (8.2,-0.75) {removable\\domino column\\now};

  \draw[->,black,line width = 0.9pt] (removablenow.west)--(6.3,-1.15);

  \draw[->,black!75,line width = 1.1pt] (6.6,-3.25)--(10.2,-3.25);

  \node[font = \small,align = center] at (8.4,-2.6) {delete columns\\$6,5$};

  \node[font = \small] at (3,-6.6) {$\nu = (6,6,6,6,4,2)$};

  \node[font = \small] at (13,-6.6) {$\mu = (4,4,4,4,4,2)$};

\end{tikzpicture}
\endgroup
\caption{Deleting column $6$ and then column $5$ reduces $T$ to $T_0 = \{D_0,R\}$.}
\end{figure}

\begin{example}
\label{ex:free_columns}
Let $\lambda = (3,3,3,3,2,2)$. Figure~\ref{fig:free_columns}
shows a nonwrapping tiling $T$ and its reduction
$T_0 = \{D_0,R\}$, with $Y_\lambda$ in gray.
Deleting column $6$, marked by the dashed outline, removes
$D_3$ and $D_4$. Deleting column $5$ then removes $D_1$
and $D_2$, leaving $T_0$. The maximal tail of
$\mu = (4,4,4,4,4,2)$ has odd length $5$, so $T_0$ is reduced.
Removing $D_0$ alone would give $(3,3,4,4,4,2)$,
which is not dominant.
\end{example}

\begin{samepage}

\begin{definition}
\label{def_euler_labels}
For $\lambda\in P_n$, let \defin{$\mathcal T(\lambda)$} be the set of all reduced tilings starting from $Y_\lambda$, including the empty tiling.
Distinct reduced tilings may have the same endpoint.
\end{definition}

The following recursion computes $\mathcal T(\lambda)$:
\begin{enumerate}
\item Include the empty tiling, with endpoint $\lambda$.
\item For each $\blacktriangle$-ribbon $R$ that can be added to $Y_\lambda$ and uses a row below the maximal tail of $\lambda$, let $\sigma$ be the new weight. Adjoin $R$ to each tiling in $\mathcal T(\sigma)$.
\item\label{defn_tiling_shift} If $\lambda_1 = \lambda_2 = a$ and $n\ge3$, construct $\mathcal T(\lambda_3,\ldots,\lambda_n)$ in rank $n-2$. For each tiling with endpoint $\mu$ satisfying $\mu_1>a$, shift its tiles down two rows and add $\mu_1-a$ upper dominoes. The new endpoint is $(\mu_1,\mu_1,\mu)$.
\end{enumerate}
\end{samepage}

After either construction, we keep only reduced tilings and identify outputs with the same set of tiles. In ranks zero and one, include only the empty tiling.

\begin{example}
\label{ex:finite_euler_labels}
For $\lambda = (3,3,3,3,2,2)$, the three reduced tilings and their signed Euler terms are:
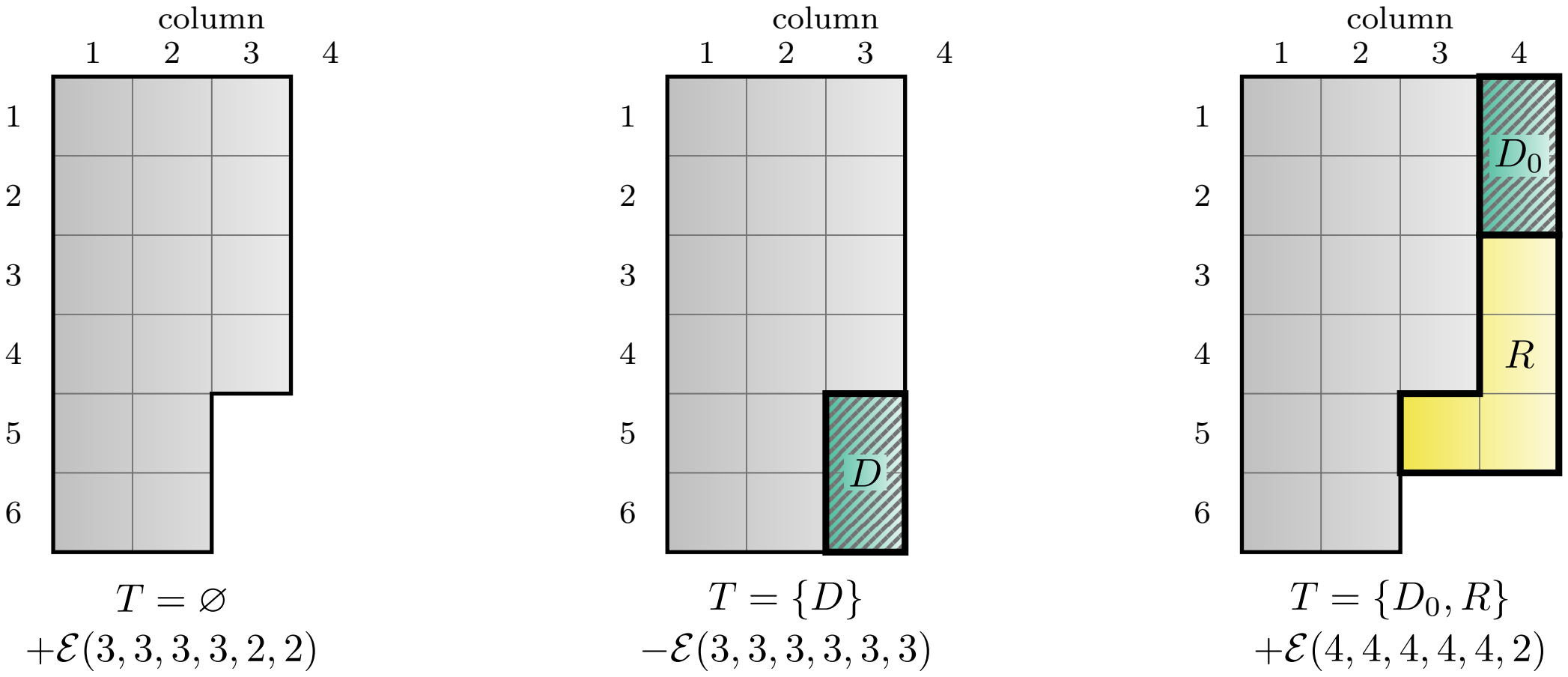
\begin{center}
\begin{tikzpicture}[x = 0.70cm, y = 0.70cm]
  \foreach \offset in {0,7.75,15} {
    \begin{scope}[shift = {(\offset,0)}]
      \shadebase{0}{1/3,2/3,3/3,4/3,5/2,6/2}
      \foreach \row/\endpoint in {1/3,2/3,3/3,4/3,5/2,6/2} {
        \foreach \col in {1,...,\endpoint} {
          \draw[black!55,line width = 0.3pt]
            (\col-1,-\row) rectangle (\col,1-\row);

        }
      }
      \draw[black,line width = 1pt]
        (0,0)--(3,0)--(3,-4)--(2,-4)--(2,-6)--(0,-6)--cycle;

      \foreach \row in {1,...,6} {
        \node[font = \scriptsize,anchor = east] at (-0.2,0.5-\row) {\row};

      }
      \foreach \col in {1,...,4} {
        \node[font = \scriptsize] at (\col-0.5,0.3) {\col};

      }
      \node[font = \scriptsize] at (2,0.75) {column};

    \end{scope}
  }
  \node[font = \small] at (1.5,-6.60) {$T = \varnothing$};

  \node[font = \small] at (1.5,-7.25) {$+\mathcal E(3,3,3,3,2,2)$};

  \begin{scope}[shift = {(7.75,0)}]
    \shadetile{green}{(2,-4) rectangle (3,-6)}
    \path[ribbon hatch] (2,-4) rectangle (3,-6);

    \draw[black!55,line width = 0.3pt] (2,-5)--(3,-5);

    \draw[ribbon outline, line width = 0.06cm] (2,-4) rectangle (3,-6);

    \node[ribbon label,on tile = green] at (2.5,-5) {$D$};

    \node[font = \small] at (1.5,-6.60) {$T = \{D\}$};

    \node[font = \small] at (1.5,-7.25) {$-\mathcal E(3,3,3,3,3,3)$};

  \end{scope}

  \begin{scope}[shift = {(15,0)}]
    \shadetile{green}{(3,0) rectangle (4,-2)}
    \path[ribbon hatch] (3,0) rectangle (4,-2);

    \draw[black!55,line width = 0.3pt] (3,-1)--(4,-1);

    \draw[ribbon outline, line width = 0.06cm] (3,0) rectangle (4,-2);

    \shadetile{yellow}{
      (3,-2)--(4,-2)--(4,-5)--(2,-5)--(2,-4)--(3,-4)--cycle}
    \draw[black!55,line width = 0.3pt]
      (3,-3)--(4,-3) (3,-4)--(4,-4) (3,-4)--(3,-5);

    \draw[ribbon outline, line width = 0.06cm]
      (3,-2)--(4,-2)--(4,-5)--(2,-5)--(2,-4)--(3,-4)--cycle;

    \node[ribbon label,on tile = green] at (3.5,-1) {$D_0$};

    \node[ribbon label,on tile = yellow] at (3.5,-3.5) {$R$};

    \node[font = \small] at (2,-6.60) {$T = \{D_0,R\}$};

    \node[font = \small] at (2,-7.25) {$+\mathcal E(4,4,4,4,4,2)$};

  \end{scope}
\end{tikzpicture}
\end{center}
The last tiling is $T_0$ from Example~\ref{ex:free_columns}. Its lower ribbon $R$, shifted up two rows and viewed as a one ribbon tiling, belongs to $\mathcal T(\lambda_3,\ldots,\lambda_n) = \mathcal T(3,3,2,2)$. Step~3 adds the upper domino $D_0$.
\end{example}

\begin{proposition}
\label{thm:compact_recursion_complete}
The recursion computes $\mathcal T(\lambda)$ in finitely many steps.
\end{proposition}
\begin{proof}
Induct on rank and, at fixed rank, on $\mathsf{d}(\lambda)$. Step~2 has finitely many choices and lowers this vector by Lemma~\ref{lem:gap_descent}. Step~3 lowers the rank. Both constructions give tilings: in step~3, add the upper dominoes first, then the lower tiles. The last condition makes every output reduced.

Conversely, let $T\in\mathcal T(\lambda)$ be nonempty. If an addition order begins outside the tail, remove its first ribbon. The remainder is reduced, since any removable domino column would also be removable in $T$. Induction and step~2 recover $T$.

Otherwise every addition order starts with an upper domino, by Corollary~\ref{cor:non_domino_descent}, and Lemma~\ref{lem:frozen_upper_pair} confines all nondominoes to the lower rows. In rank two, the last domino would be removable, so this case is impossible. For $n\ge3$, write the endpoint as $(c,c,\mu)$, with $c>a = \lambda_1 = \lambda_2$. Dominance gives $c\ge\mu_1$. If $c>\mu_1$, the last upper domino is removable. Hence $c = \mu_1$. Removable domino columns of the full and lower tilings correspond, so the lower tiling is reduced. Induction and step~3 recover $T$.
\end{proof}

\begin{proof}[Proof of Theorem~\ref{thm_main_character_formula}]
The set $\mathcal T(\lambda)$ is finite by Proposition~\ref{thm:compact_recursion_complete}. Apply Lemma~\ref{lem:unique_domino_completion} to the nonwrapping expansion~\eqref{eq:signed_ribbon_inverse}. For a reduced tiling $T$ with $\mu = \nu(T)$ and $r = \lfloor\tau(\mu)/2\rfloor$, its completion family contributes
\[
(-1)^{|T|}
\sum_{m_1 \ge \ldots \ge m_r \ge 0}
(-1)^{\sum_i m_i}
\sch\: \nabla\!\left(\mu-\sum_i m_i\beta_i\right)
 = (-1)^{|T|}\mathcal E(\mu)
\]
by~\eqref{eq:euler_kac_series}. Corollary~\ref{cor:path_expansion} justifies regrouping at each weight, so summing these family contributions proves the formula.
\end{proof}

\begin{example}
For $n = 3$, let $V$ be the natural module. Our parity convention gives $L(0,0,-1)\cong\Pi V$. The two reduced tilings are shown below, with $Y_{(0,0,-1)}$ in gray.

\begin{center}
\begin{tikzpicture}[x = 0.70cm, y = 0.70cm]
  \foreach \shift in {0,7} {
    \begin{scope}[shift = {(\shift,0)}] 
      \shadebase{-2}{1/0,2/0,3/-1}
      \foreach \row/\endpoint in {1/0,2/0,3/-1} {
        \foreach \col in {-1,...,\endpoint} {
          \draw[black!55,line width = 0.3pt]
            (\col-1,-\row) rectangle (\col,1-\row);

        }
      }
      \foreach \row in {1,2,3} {
        \node[font = \scriptsize,anchor = east] at (-2.15,0.5-\row) {\row};

      }
      \foreach \col in {-1,0,1} {
        \node[font = \scriptsize] at (\col-0.5,0.28) {\col};

      }
      \node[font = \scriptsize] at (-0.5,0.75) {column};

      \node at (-3.3,-1.5) {$\ldots$};

    \end{scope}
  }
  \draw[ribbon outline, line width = 0.06cm]
    (-2,0)--(0,0)--(0,-2)--(-1,-2)--(-1,-3)--(-2,-3);

  \node[font = \small] at (-1,-3.55) {$T = \varnothing$};

  \node[font = \small] at (-1,-4.20) {$+\mathcal E(0,0,-1)$};

  \begin{scope}[shift = {(7,0)}]
    \shadetile{yellow}{
      (0,0)--(1,0)--(1,-3)--(-1,-3)--(-1,-2)--(0,-2)--cycle}
    \foreach \row/\col in {1/1,2/1,3/0,3/1} {
      \draw[black!55,line width = 0.3pt]
        (\col-1,-\row) rectangle (\col,1-\row);

    }
    \draw[ribbon outline, line width = 0.06cm]
      (0,0)--(1,0)--(1,-3)--(-1,-3)--(-1,-2)--(0,-2)--cycle;

    \draw[black,line width = 1pt] (-2,0)--(1,0)--(1,-3)--(-2,-3);

    \node[ribbon label,on tile = yellow] at (0.5,-1.5) {$R$};

    \node[font = \small] at (-0.5,-3.55) {$T = \{R\}$};

    \node[font = \small] at (-0.5,-4.20) {$-\mathcal E(1,1,1)$};

  \end{scope}
\end{tikzpicture}
\end{center}
Theorem~\ref{thm_main_character_formula} and~\eqref{eqn_Euler_char} give
\[
\begin{aligned}
\sch\: L(0,0,-1)& = \mathcal E(0,0,-1)-\mathcal E(1,1,1),\\
\mathcal E(0,0,-1)& = \sum_{j = 1}^{3}(e^{-\varepsilon_j}-e^{\varepsilon_j})+e^{\varepsilon_1+\varepsilon_2+\varepsilon_3},\\
\mathcal E(1,1,1)& = e^{\varepsilon_1+\varepsilon_2+\varepsilon_3}.
\end{aligned}
\]
\end{example}

\begin{example}
\label{ex:adjoint}
Let $\mathfrak g = \mathfrak p(3)$. Its derived ideal $\mathfrak{spe}(3)$ is the simple module $L(0,-1,-1)$, whose highest weight vector is odd. The four reduced tilings for $(0,-1,-1)$ give its Euler terms:
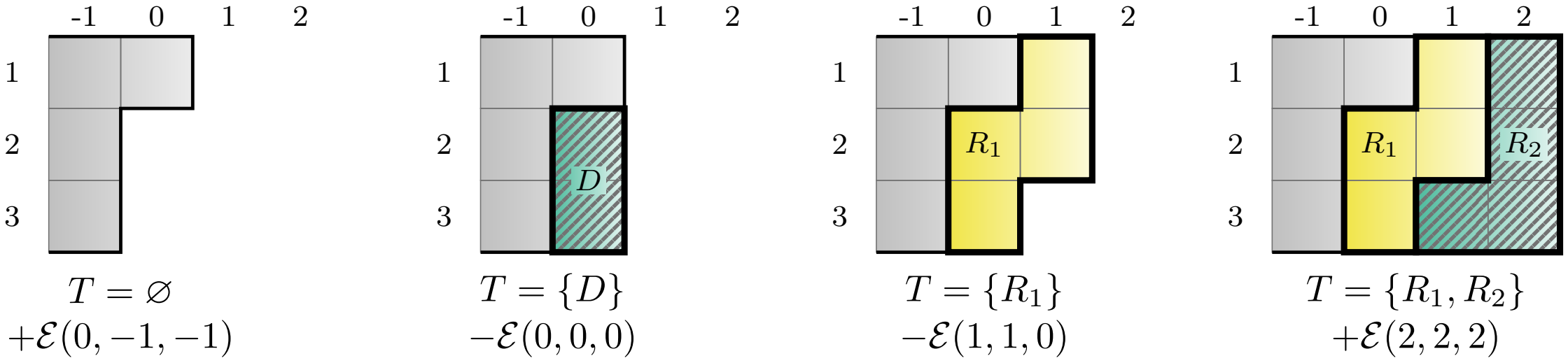
\begin{center}
\begingroup
\newcommand{\adjointbase}{%
  \shadebase{-2}{1/0,2/-1,3/-1}
  \foreach \row/\endpoint in {1/0,2/-1,3/-1} {
    \foreach \col in {-1,...,\endpoint} {
      \draw[black!55,line width = 0.3pt]
        (\col-1,-\row) rectangle (\col,1-\row);

    }
    \node[font = \scriptsize,anchor = east] at (-2.2,0.5-\row) {\row};

  }
  \draw[black,line width = 0.9pt]
    (-2,0)--(0,0)--(0,-1)--(-1,-1)--(-1,-3)--(-2,-3);

  \foreach \col in {-1,0,1,2} {
    \node[font = \scriptsize] at (\col-0.5,0.28) {\col};

  }
}
\newcommand{\adjointfirst}{%
  \shadetile{yellow}{
    (0,0)--(1,0)--(1,-2)--(0,-2)--(0,-3)--(-1,-3)--(-1,-1)--(0,-1)--cycle}
  \foreach \row/\col in {1/1,2/0,2/1,3/0} {
    \draw[black!55,line width = 0.3pt]
      (\col-1,-\row) rectangle (\col,1-\row);

  }
  \draw[ribbon outline, line width = 0.06cm]
    (0,0)--(1,0)--(1,-2)--(0,-2)--(0,-3)--(-1,-3)--(-1,-1)--(0,-1)--cycle;

  \node[ribbon label,font = \scriptsize,on tile = yellow] at (-0.5,-1.5) {$R_1$};

}
\begin{tikzpicture}[x = 0.68cm,y = 0.68cm]
  \foreach \offset in {0,6,11.5,17} {
    \begin{scope}[shift = {(\offset,0)}]\adjointbase\end{scope}
  }
  \node[font = \small] at (-1,-3.55) {$T = \varnothing$};

  \node[font = \small] at (-1,-4.2) {$+\mathcal E(0,-1,-1)$};

  \begin{scope}[shift = {(6,0)}]
    \shadetile{green}{(-1,-1) rectangle (0,-3)}
    \path[ribbon hatch] (-1,-1) rectangle (0,-3);

    \draw[black!55,line width = 0.3pt] (-1,-2)--(0,-2);

    \draw[ribbon outline, line width = 0.06cm] (-1,-1) rectangle (0,-3);

    \node[ribbon label,font = \scriptsize,on tile = green] at (-0.5,-2) {$D$};

    \node[font = \small] at (-1,-3.55) {$T = \{D\}$};

    \node[font = \small] at (-1,-4.2) {$-\mathcal E(0,0,0)$};

  \end{scope}
  \begin{scope}[shift = {(11.5,0)}]
    \adjointfirst
    \node[font = \small] at (-0.5,-3.55) {$T = \{R_1\}$};

    \node[font = \small] at (-0.5,-4.2) {$-\mathcal E(1,1,0)$};

  \end{scope}
  \begin{scope}[shift = {(17,0)}]
    \adjointfirst
    \shadetile{green}{
      (1,0)--(2,0)--(2,-3)--(0,-3)--(0,-2)--(1,-2)--cycle}
    \path[ribbon hatch]
      (1,0)--(2,0)--(2,-3)--(0,-3)--(0,-2)--(1,-2)--cycle;

    \foreach \row/\col in {1/2,2/2,3/1,3/2} {
      \draw[black!55,line width = 0.3pt]
        (\col-1,-\row) rectangle (\col,1-\row);

    }
    \draw[ribbon outline, line width = 0.06cm]
      (1,0)--(2,0)--(2,-3)--(0,-3)--(0,-2)--(1,-2)--cycle;

    \node[ribbon label,font = \scriptsize,on tile = green] at (1.5,-1.5) {$R_2$};

    \node[font = \small] at (0,-3.55) {$T = \{R_1,R_2\}$};

    \node[font = \small] at (0,-4.2) {$+\mathcal E(2,2,2)$};

  \end{scope}
\end{tikzpicture}
\endgroup
\end{center}
The quotient $\mathfrak g/\mathfrak{spe}(3)$ is one dimensional and even. Since $\mathcal E(0,0,0) = 1$, its contribution cancels the second term, giving the adjoint supercharacter
\[
\begin{aligned}
\sch\: \mathfrak g
& = \mathcal E(0,-1,-1)-\mathcal E(1,1,0)+\mathcal E(2,2,2),\\
\mathcal E(0,-1,-1)
& = -\left(\sum_{1\le i<j\le3}e^{-\varepsilon_i-\varepsilon_j}\right)
\prod_{1\le i<j\le3}(1-e^{\varepsilon_i+\varepsilon_j}),\\
\mathcal E(1,1,0)
& = -\sum_{1\le i<j\le3}e^{\varepsilon_i+\varepsilon_j}
+e^{\varepsilon_1+\varepsilon_2+\varepsilon_3}\sum_{j = 1}^3e^{\varepsilon_j}
-e^{2(\varepsilon_1+\varepsilon_2+\varepsilon_3)},\\
\mathcal E(2,2,2)
& = -e^{2(\varepsilon_1+\varepsilon_2+\varepsilon_3)}.
\end{aligned}
\]
Thus
\[
\sch\: \mathfrak g
 = \sum_{i,j = 1}^3e^{\varepsilon_i-\varepsilon_j}
-\sum_{1\le i\le j\le3}e^{\varepsilon_i+\varepsilon_j}
-\sum_{1\le i<j\le3}e^{-\varepsilon_i-\varepsilon_j}.
\]
\end{example}

\subsection{Ordinary characters, dimensions, and superdimensions}
\label{subsection_ordinary_dimensions}

We write $x_j = e^{\varepsilon_j}$, $\mathbf i = \sqrt{-1}$, and let $\delta(\mu)\in\{0,1\}$ satisfy $\delta(\mu)\equiv\sum_j\mu_j \! \pmod 2$. Since the weight space $L(\lambda)_\mu$ has parity $p(\mu)$,
\begin{equation}
\label{eq:ordinary_from_super}
\ch\: L(\lambda)(x_1,\ldots,x_n)
 = \mathbf i^{\delta(\lambda)}\sch\: L(\lambda)(\mathbf i x_1,\ldots,\mathbf i x_n).
\end{equation}
Thus dimension is obtained by evaluating the supercharacter at $x_j = \mathbf i$ and multiplying by $\mathbf i^{\delta(\lambda)}$, while superdimension is $\operatorname{sdim}L(\lambda) = \sch\: L(\lambda)(1,\ldots,1)$.

For $\nu\in P_n$ and $S\subseteq\Delta_{\overline1}^+(\mathfrak r_\nu)$, write $\alpha_S = \sum_{\alpha\in S}\alpha$.
For each $T\in\mathcal T(\lambda)$ and $S\subseteq\Delta_{\overline1}^+(\mathfrak r_{\nu(T)})$ such that $\nu(T)-\alpha_S+\rho$ is regular, let $w_{T,S}\in W$ be the unique element for which
\[
\mu_{T,S} := w_{T,S}\bigl(\nu(T)-\alpha_S+\rho\bigr)-\rho\in P_n,
\qquad \varepsilon_{T,S} := (-1)^{\ell(w_{T,S})}.
\]
Terms with $\nu(T)-\alpha_S+\rho$ singular are omitted from the dimension and superdimension sums below. For $\mu\in P_n$, let $L_{\mathfrak g_0}(\mu)$ denote the simple $\mathfrak g_0$-module of highest weight $\mu$.

\begin{corollary}
\label{cor_ordinary_dimension}
For every $\lambda\in P_n$,
\begin{align}
\ch\: L(\lambda)
& = e^{-\rho}R_0^{-1}\sum_{T\in\mathcal T(\lambda)}(-1)^{|T|}
\sum_{S\subseteq\Delta_{\overline1}^{+}(\mathfrak r_{\nu(T)})}\mathcal F_W(e^{\nu(T)-\alpha_S+\rho}),
\label{eq:ordinary_character_formula}\\
\dim L(\lambda)
& = \sum_{T\in\mathcal T(\lambda)}(-1)^{|T|}
\sum_{S\subseteq\Delta_{\overline1}^{+}(\mathfrak r_{\nu(T)})}\varepsilon_{T,S}\dim L_{\mathfrak g_0}(\mu_{T,S}),
\label{eq:dimension_formula}\\
\operatorname{sdim}L(\lambda)
& = \sum_{T\in\mathcal T(\lambda)}(-1)^{|T|+p(\nu(T))}
\sum_{S\subseteq\Delta_{\overline1}^{+}(\mathfrak r_{\nu(T)})}(-1)^{|S|}\varepsilon_{T,S}\dim L_{\mathfrak g_0}(\mu_{T,S}).
\label{eq:superdimension_formula}
\end{align}
\end{corollary}

Recall the Weyl dimension formula
\[
\dim L_{\mathfrak g_0}(\mu)
 = \prod_{1\le r<s\le n}\frac{\mu_r - \mu_s + s - r}{s - r},
\qquad 
\mbox{where }
\mu \in P_n.
\]

For analogous dimension and superdimension formulas for Euler terms in the $\mathfrak{gl}(m|n)$ and $\mathfrak{osp}(m|2n)$ cases, see~\cite[Corollaries~A.5.3 and~7.2.8, respectively]{GH23}. The periplectic superdimension was computed using the Duflo--Serganova functor in~\cite[Theorem~4.2.1]{ES22}. To compare conventions, reverse their increasing coordinates and multiply their formula, normalized with an even highest weight vector, by $(-1)^{p(\lambda)}$.

\newcommand{\etalchar}[1]{$^{#1}$}
\providecommand{\bysame}{\leavevmode\hbox to3em{\hrulefill}\thinspace}
\providecommand{\MR}{\relax\ifhmode\unskip\space\fi MR }
\providecommand{\MRhref}[2]{%
  \href{http://www.ams.org/mathscinet-getitem?mr=#1}{#2}
}

\renewcommand{\bibliofont}{\small}


\begin{thebibliography}{BDEA{\etalchar{+}}19}
\setlength{\itemsep}{0pt}
\setlength{\parsep}{0pt}
\setlength{\parskip}{0pt}

\bibitem[BDEA{\etalchar{+}}19]{Banff}
Martina Balagovi\'{c}, Zajj Daugherty, Inna Entova-Aizenbud, Iva Halacheva,
  Johanna Hennig, Mee~Seong Im, Gail Letzter, Emily Norton, Vera Serganova, and
  Catharina Stroppel, \emph{Translation functors and decomposition numbers for
  the periplectic {L}ie superalgebra {$\mathfrak{p}(n)$}}, Math. Res. Lett.
  \textbf{26} (2019), no.~3, 643--710.

\bibitem[EAS22]{ES22}
Inna Entova-Aizenbud and Vera Serganova, \emph{Duflo--{S}erganova functor and
  superdimension formula for the periplectic {L}ie superalgebra}, Algebra
  Number Theory \textbf{16} (2022), no.~3, 697--729.

\bibitem[GH23]{GH23}
Maria Gorelik and Thorsten Heidersdorf, \emph{Gruson--{S}erganova character
  formulas and the {D}uflo--{S}erganova cohomology functor}, J. Reine Angew.
  Math. \textbf{798} (2023), 1--54.

\bibitem[GS10]{GS10}
Caroline Gruson and Vera Serganova, \emph{Cohomology of generalized
  supergrassmannians and character formulae for basic classical {L}ie
  superalgebras}, Proc. Lond. Math. Soc. (3) \textbf{101} (2010), no.~3,
  852--892.

\bibitem[HIR21]{HIR21}
Crystal Hoyt, Mee~Seong Im, and Shifra Reif, \emph{Denominator identities for
  the periplectic {L}ie superalgebra}, J. Algebra \textbf{567} (2021),
  459--474.

\bibitem[HK21]{HK21}
Byung-Hak Hwang and Jae-Hoon Kwon, \emph{Ribbon tiling and character formula
  for periplectic lie superalgebras}, arXiv:2101.05642v1, 2021. The authors withdrew
  the paper in version 2. We cite it for the ribbon definitions and the
  bead ribbon correspondence.

\bibitem[IRS21]{IRS21}
Mee~Seong Im, Shifra Reif, and Vera Serganova, \emph{Grothendieck rings of
  periplectic {L}ie superalgebras}, Math. Res. Lett. \textbf{28} (2021), no.~4,
  1175--1195.

\end{thebibliography}
\end{document}